\documentclass{amsart}
\usepackage{amssymb,  latexsym, ulem}

\usepackage[all]{xy}

\newtheorem{theorem}{Theorem}[section]
\newtheorem{lemma}[theorem]{Lemma}
\newtheorem{sublemma}[theorem]{Sublemma}
\newtheorem{corollary}[theorem]{Corollary}
\newtheorem{proposition}[theorem]{Proposition}

\theoremstyle{definition}
\newtheorem{definition}[theorem]{Definition}

\theoremstyle{remark}
\newtheorem{remark}[theorem]{Remark}

\newcommand{\lem}[2]{\begin{lemma}\label{#1} #2\end{lemma}}

\newcommand{\prop}[2]{\begin{proposition}\label{#1}#2\end{proposition}}

\newcommand{\thm}[2]{\begin{theorem}\label{#1}#2\end{theorem}}

\newcommand{\cor}[2]{\begin{corollary}\label{#1}#2\end{corollary}}

\renewcommand{\labelenumi}{\arabic{enumi})}
\newcommand{\al}{\alpha}
\newcommand{\be}{\beta}
\newcommand{\ga}{\gamma}

\newcommand{\de}{\delta}
\newcommand{\De}{{\Delta}}

\newcommand{\ze}{\zeta}
\newcommand{\et}{\eta}
\renewcommand{\th}{\theta}

\newcommand{\si}{\sigma}

\newcommand{\ph}{\varphi}

\newcommand{\Om}{{\Omega}}

\newcommand{\barr}{\begin{array}}
\newcommand{\ear}{\end{array}}
\newcommand{\bsk}{\begin{array}{rcl}}
\newcommand{\esk}{\end{array}}
\newcommand{\skh}{\begin{eqnarray*}}
\newcommand{\sko}{\end{eqnarray*}}
\newcommand{\bcss}{\begin{cases}}
\newcommand{\ecss}{\end{cases}}

\newcommand{\AL}[1]{\begin{align*}#1\end{align*}}
\newcommand{\ALr}[2]{$$\begin{aligned}#1\end{aligned}\lnr{#2}$$}
\newcommand{\ALeqno}[2]{$$\begin{aligned}#1\end{aligned}\leqno{#2}$$}

\newcommand{\AR}[2]{$$\begin{array}{#1}#2\end{array}$$}

\newcommand{\cass}[1]{\begin{cases}#1\ecss}
\newcommand{\ak}{\quad}

\newcommand{\xyM}[1]{$$\xymatrix@R10pt{#1}$$}
\newcommand{\xyMr}[2]{$$\vcenter{\xymatrix@R10pt{#1}}\lnr{#2}$$}
\renewcommand{\Xy}[2]{$$\xymatrix@=#1pt{#2}$$}
\newcommand{\Xyr}[3]{$$\vcenter{\xymatrix@=#1pt{#2}}\lnr{#3}$$}
\newcommand{\Xyrs}[4]{$$\vcenter{\xymatrix@=#1pt{#2}}\lnrs{#4}{#3}$$}
\newcommand{\xR}[2]{$\xymatrix@R#1pt{#2}$}
\newcommand{\xyR}[2]{$$\xymatrix@R#1pt{#2}$$}
\newcommand{\xyRr}[3]{$$\vcenter{\xymatrix@R#1pt{#2}}\lnr{#3}$$}
\newcommand{\xyRrs}[4]{$$\vcenter{\xymatrix@R#1pt{#2}}\lnrs{#4}{#3}$$}
\newcommand{\EN}[1]{\begin{enumerate}#1\end{enumerate}}
\newcommand{\arr}{\ar[r]}
\newcommand{\ard}{\ar[d]}

\newcommand{\wt}[1]{\widetilde{#1}}

\newcommand{\Z}{\mathbb Z}

\newcommand{\Zp}{{\mathbb Z}_{(p)}}
\newcommand{\F}{{\mathbb F}_p}

\def\o+{\oplus}
\newcommand{\Op}{\bigoplus}

\newcommand{\ox}{\otimes}

\newcommand{\e}{{\rm Ext}}
\newcommand{\lnb}{\refstepcounter{theorem}\leqno(\thetheorem)}
\newcommand{\lnr}[1]{\lnb\label{#1}}
\newcommand{\nr}{\refstepcounter{theorem}\thetheorem}
\newcommand{\kko}[1]{(\ref{#1})}
\newcommand{\mbx}[1]{\quad\mbox{#1}\quad}
\newcommand{\cf}{{\it cf.}\ }
\newcommand{\sus}{\subset }

\newcommand{\cg}{\equiv}

\newcommand{\lrk}[1]{\left\langle #1\right\rangle}

\newcommand{\qand}{\mbx{and}}
\newcommand{\eR}{\et_R}
\newcommand{\Lt}{\left}
\newcommand{\Rt}{\right}
\newcommand{\LR}[1]{\Lt(#1\Rt)}
\newcommand{\cln}{\colon}
\renewcommand{\O}[1]{\overline{#1}}
\newcommand{\C}[2]{{#1\choose #2}}

\newcommand{\mx}[1]{\begin{matrix}#1\end{matrix}}

\newcommand{\da}{\mathfrak{a}}

\newcommand{\dg}{\mathfrak{g}}
\newcommand{\dk}{\mathfrak{k}}
\newcommand{\dI}{\mathfrak{I}}
\newcommand{\dpe}{\mathfrak{p}}

\newcommand{\dx}{\mathfrak{x}}
\newcommand{\dy}{\mathfrak{y}}

\newcommand{\dz}{\mathfrak{z}}

\newcommand{\dw}{\mathfrak{w}}

\newcommand{\xar}{\xrightarrow}
\newcommand{\U}[2]{\uline{#1}_{#2}}

\newcommand{\wh}[1]{\widehat{#1}}

\newcommand{\rmod}{{\rm mod} }

\newcommand{\p}{\noindent {\it Proof.} }
\newcommand{\q}{\hfill $\qed$ \medskip}

\newcommand{\mi}[1]{(-1)^{#1}}
\newcommand{\tmi}{^{-1}}
\newcommand{\te}[1]{^{e(#1)}}
\newcommand{\tme}[1]{^{-e(#1)}}
\newcommand{\tpe}[2]{^{p^{#1}e(#2)}}
\newcommand{\tmpe}[2]{^{-p^{#1}e(#2)}}
\newcommand{\mpt}[1]{^{-p^{#1}}}
\newcommand{\nm}{{n-1}}
\newcommand{\nmm}{{n-2}}

\renewcommand{\b}[2]{b_{#1,#2}}

\newcommand{\tp}[1]{t_1^{p^{#1}}}
\newcommand{\pt}[1]{^{p^{#1}}}
\renewcommand{\u}{v_{n-1}}
\newcommand{\vm}{v_{n-1}}
\newcommand{\kh}[3]{(h_{#1})_{#2/#3}}
\newcommand{\khh}[3]{(h_{#1}h_{#2})_{#3}}

\newcommand{\bt}[2]{(t_1^{p^{#1}})_{#2}}

\newcommand{\hsp}{\hspace}
\newcommand{\hs}[1]{\hspace{.#1in}}
\newcommand{\vsp}{\vspace}

\newcommand{\hc}[1]{\left[#1\right]}

\begin{document}

\title[The first cohomology of $M^1_{n-1}$ for an odd prime and  $n\ge 4$]{The first cohomology of the monochromatic comodule $M^1_{n-1}$ for an odd prime and $n\ge 4$ }
\author{ Katsumi Shimomura}
\address{Department of Mathematics, Faculty of Science, Kochi University, Kochi,
780-8520, Japan}
\email{katsumi@kochi-u.ac.jp}
\author{Mao-no-suke Shimomura}
\email{mao.shimomura@outlook.jp}



\begin{abstract}
From the view point of chromatic stable homotopy theory,
it is interesting to know
the structure of the cohomology of the monochromatic comodules $M^s_n$.
In the previous paper in Nagoya Mathematical Journal, R.~Kato and the first author tried to determine $H^1M^1_n$ for $n\ge 3$, and now we find an error in the computation of it.
In this paper, we make an elementary computation on the cobar complex, and determine $H^1M^1_{n}$ for an odd prime and $n\ge 3$.
\end{abstract}
\maketitle

\section{Introduction}

The chromatic stable homotopy theory is introduced by Miller, Ravenel and Wilson \cite{mrw}.
For each prime number $p$, consider the Brown-Peterson spectrum $BP$, which yields the Hopf algebroid
$$
(BP_*, BP_*(BP))=(\Zp[v_1,v_2,\dots], BP_*[t_1,t_2,\dots]),
$$
where the polynomial generators $v_i$'s and $t_i$'s have  degrees $|v_i|=|t_i|=2(p^i-1)=e(i)q$ for 
$$
q=2p-2\qand 
e(k)=(p^k-1)/(p-1) \ak (k\ge 0). \lnr{qe}
$$
We abbreviate
$$
H^{s,t} M=\e_{BP_*(BP)}^{s,t}(BP_*,M)
$$
for a $BP_*(BP)$-comodule $M$.
In \cite{mrw}, Miller, Ravenel and Wilson introduce a monochromatic comodule $M^s_n$ for non-negative integers $s$ and $n$,
and show that the structures of $H^*M^s_n$'s play a central role in the chromatic homotopy theory.
These cohomologies are inductively computed by the Bockstein spectral sequences $H^*M^{s-1}_{n+1}\Rightarrow H^*M^s_n$ starting from $H^*M^0_{n+s}$.  Ravenel \cite{r:book} shows
$$
H^*M^0_n\cong K(n)_*\ox H^*S(n)_* \lnr{M=Sn}
$$
for the dual of  the $n$-th Morava stabilizer algebra 
$$
S(n)_*=\F[t_1,t_2,\dots]/(t_i\pt n-t_i:i\ge 1). \lnr{Sn}
$$
Here, $K(n)$ denotes the $n$-th Morava $K$-theory spectrum, and $K(n)_*=\F[v_n,v_n^{-1}]$ is its coefficient algebra.
One of the celebrated results is the Morava vanishing theorem: $H^tM^0_n=0$ for $t>n^2$ if $(p-1)\nmid n$. 
 So far, we know the structure of $H^*M^s_n$ for pairs of small numbers  $(s,n)$. 
For example, for an odd prime number $p$, we know the structures of the following cohomologies;
%
%
\AL{
H^tM^0_n\ (\text{or } H^tS(n)_*)&\mbx{for $t\le 2$, or $n\le 3$ and $p\ge 5$\ak (\cf \cite[Chap.~6]{r:book})}\\
H^0M^1_{n-1}&\mbx{(\cite{mrw})} \\ 
H^0M^2_{n-2}&\mbx{(\cite{mrw} $n=2$), (\cite{n} $n=3$), (\cite{s90} $n\ge 4$)}\\
H^1M^1_{n-1}&\mbx{(\cite{mrw} $n=1$), (\cite{st}, \cite{as} $n=2$), (\cite{ss} $n=3$).}
}
See \kko{H0Sn} and \kko{H0H2} for the structure of the modules $H^tS(n)_*$ for $t\le 2$, and $H^0M^1_\nm$ for an odd prime $p$ and $n\ge 4$.
The cohomology 
$H^1M^1_{n-1}$ for an odd prime $p$ and $n\ge 4$ would be the next target to determine.
The cohomology was determined in \cite{ks}, which involves hard computation and unfortunately the proof of \cite[Lemma 5.9]{ks}  for the case $[l]=n-2$ is not correct. Indeed, $\wt\th h_{n-3}=u^{e(n-2)+p^{n-3}}b_{2n-5}\cg 0$ there. 
So the integer $a(0,n-2,s)$, which is our $a(n-2,s,0)$, is not correct (the correct value is given in (\ref{ajsk}.2) below).
In this paper, we make routine and elementary computation to determine $H^1M^1_{n-1}$, 
working on the cobar complexes of  $E(n)_*(E(n))$-comodules.
Here, $E(n)$ is the $n$-th Johnson-Wilson spectrum, which induces the Hopf algebroid
$$
(E(n)_*,E(n)_*(E(n)))=(\Zp[v_1,\dots,v_n,v_n^{-1}], E(n)_*\ox_{BP_*}BP_*(BP)\ox_{BP_*}E(n)_*)
$$
with the  inherited structure maps from the Hopf algebroid $BP_*(BP)$.
 We notice that 
$$
H^{t}M^s_{n-s}\cong \e_{E(n)_*(E(n))}^t(E(n)_*,E(n)_*\ox_{BP_*}M^s_{n-s})
$$
by the Miller-Ravenel change of rings theorem.

The structure of cohomologies $H^0S(n)_*$ and $H^1S(n)_*$  for $n\ge 2$ are determined in \cite[\S 6]{r:book} as follows:
 \ALr{
H^0S(n)_*&=\F \qand  H^1S(n)_*=\F\lrk{\ze_n}\o+ \Op_{j=0}^{n-1} \F\lrk{ h_j} 
}{H0Sn}
for the generators $\ze_n\in H^{1,0}S(n)_*$ and $h_j\in H^{1,p^jq}S(n)_*$ with
$
h_j=\hc{t_1\pt j}$.
Here, $[x]$ denotes the cohomology class represented by a cocycle $x$.
Let $\xi\in H^tS(n)_*$ be a generator represented by a cocycle $x\in \Om^t_{S(n)_*}\F$, the cobar complex for $H^*S(n)_*$.
Then, 
$$
(\xi)_s\in H^tM^0_n \qand
(\xi)_{s/a}\in H^tM^1_{n-1}
$$ denote elements represented by cocycles whose leading terms are $v_n^sx$ and $v_n^sx/\u^a$, respectively.
We notice that an element $(\xi)_{s/a}$ generates a submodule of $H^tM^1_{n-1}$ isomorphic to $k_*/(\u^a)$:
$$
k_*\lrk{(\xi)_{s/a}}\cong k_*/(\u^a),
$$
where
$$
k_*=k(n-1)_*=\F[\u].
$$
We introduce a set $A$ of triple integers:
\ALr{
A=\big\{(j,s,k): &\ 0\le j\le n-2,\ p\nmid s\ \text{ and }\ k\ge 0 \ \text{ with}\\
&k\not \cg j \ \ (n-1),\ak p\nmid (s+1) \mbx{or} p^2\mid (s+1)\big\}\\
&\hspace{-.5in} \setminus \big\{(n-2,e(n-2),0)\big\}.
}{A}
We define integers $a(j,s,k)$ for $(j,s,k)\in A$ 
as follows:

\noindent
For $k=0$ and $0\le j\le n-3$,
\ALeqno{
a(0,s,0)&=2&&p\nmid (s+1) \\ 
a(0,tp^2-1,0)&= p^2-p&&\\
a(j,s,0)&=1&&1\le j\le n-3
}{(\nr .1)\label{ajsk}}
For $k=0$ and $j=n-2$,
\ALeqno{
a(n-2,s,0)&=2&&p\nmid (s-1)\\
a(n-2,tp^r+e(r),0)&=p^r&&1\le r\le n-3\\ 
a(n-2,tp^\nmm+e(n-2),0)&=2p^\nmm&&p\nmid t(t-1)\ (r= n-2)\\
a(n-2,tp^\nm+e(n-1),0)&=p^\nm+1&&p\nmid (t-1)\ (r= n-1)\\
a(n-2,tp^n+e(n),0)&=e(n)&&\ (r= n)\\
a(n-2,tp^r+e(n-2),0)&=a_r+1&&r\ge n-1,\ [r]= n-1\\
a(n-2,tp^r+e(n-2),0)&=a_r&&r\ge n,\ 1\le [r]\le n-3\\
a(n-2,tp^r+e(n-2),0)&=a_r+p^{n-2}&&r\ge n,\ [r]= n-2\\
}{(\ref{ajsk}.2)}
For $k\ge 1$, $k\not \cg j$ $(n-1)$,
\ALeqno{
a(j,s,k)&=a_k && j\not\in\{ [k]-2,[k]-1\}\\
a([k]-2,s,k)&=e(2)a_{k-1}&&j=[k]-2\\
a(0,s,1)&=e(2)&&j=k-1=0\\ 
a(0,s,k)&=e(2)a_{k-1}-1&&k>1,\ j=[k]-1=0\\ 
a([k]-1,s,k)&=e(2)a_{k-1}&&j=[k]-1\ne 0
}{(\ref{ajsk}.3)}
For $k\ge 1$, $k \cg j$ $(n-1)$, and $p\nmid (s+1)$ or $p^2\mid (s+1)$,
\ALeqno{
a(j,s,k)&=2a_k &&p\nmid (s+1),\ j\ne 0\\ 
a(0,s,k)&=2a_k+1-p &&p\nmid (s+1),\ (j=0)\\ 
a(j,tp^2-1,k)&=(p-1)a_{k+1}&&p^2\mid (s+1).
}{(\ref{ajsk}.4)}
Here, $e(i)$, $[i]$ and $a_i$  for $i\ge 0$ are the integers given respectively by
\kko{qe}, by
$$
1\le [i]\le n-1 \qand [i]\cg i\ak (n-1), \lnr{[i]}
$$
and by
\ALr{
 a_{i}&= \cass{1&i=0\\p&i=1\\pa_{i-1}&1<i\not\cg 1\ (n-1)\\pa_{i-1}+p-1&1<i\cg 1\ (n-1)}.
 }{ai}
We notice that the integer $a_i$ is the one $a_{n,i}$ given in \cite[(5.13)]{mrw}.

We also have an exact sequence
$$
0\to 
N^0_{n-1}\to M^0_{n-1}\xar{\si} M^1_{n-1}
$$
of $E(n)_*(E(n))$-comodules by definition (see the sequence above \kko{SES}), where $\si$ denotes the composite $M^0_{n-1}\to N^1_{n-1}= M^1_{n-1}$. 
The image  of the induced homomorphism $\si_*\cln H^1M^0_{n-1}\to H^1M^1_{n-1}$ is \\[-6mm]
$$
\dI_{n-1}=K_*/k_*\lrk{\wt\ze_{n-1}}\o+ \Op_{j=0}^{n-2}K_*/k_*\lrk{ h_j }
\lnr{dI}
$$

\vsp{-2mm}

\noindent
by \kko{M=Sn} and \kko{H0Sn}, where
 $K_*=K(n-1)_*=\F[\u,\u^{-1}]$. See \cite[5.2.17.~Th.]{r:book} for the generator $\wt\ze_\nm=\u^{e(n-1)}\ze_{n-1}$.

\renewcommand{\labelenumi}{\alph{enumi})}
\thm{mainA}{Let $p$ and $n$ be an odd prime number and an integer $\ge 4$, respectively.
As a $k_*$-module, the cohomology $H^1M^1_{n-1}$ is isomorphic to the direct sum of the following $k_*$-modules:
\begin{enumerate}
\item $\ze_nH^0M^1_{n-1}$, 
\item $\dI_{n-1}$,
\item $k_*\lrk{\kh{n-1}{tp-1}{p-1}}$ for $t\in \Z$, and
\item $k_*\lrk{\kh j{sp^k}{a(j,s,k)}}$ for $(j,s,k)\in A$. 
 
\end{enumerate}
}
Here, for the structure of $H^0M^1_{n-1}$, see \kko{H0H2}.

In the next section, we prove this theorem assuming  Proposition \ref{delt}.
The following sections are devoted to the proof of  the proposition.
Section three shows some important relations in the cobar complex $\Om^* E(n)_*$ relevant to the cocycle $z$ representing $\wt\ze_\nm=\u\te\nm\ze_{n-1}$.
We show additional relations in section four.
Under these relations, we prove Proposition \ref{delt} in the last section.

\section{Outline of the proof of Theorem \ref{mainA}}

Recall the definition of  the monochromatic $BP_*(BP)$-comodules $M^s_k$ \cite[(3.1)]{mrw}. We rewrite it as $E(n)_*(E(n))$-comodules:
Let $N^0_k=E(n)_*/I_k$ for the invariant prime ideal $I_k=(p,v_1,\dots, v_{k-1})$ of $E(n)_*$, and assume that $N^s_k$ is defined. Then, put $M^s_k=v_{k+s}^{-1}N^s_k$ and
define $N^{s+1}_k$ by the short exact sequence
$$
0\to N^s_k\xar{\sus} M^s_k \to N^{s+1}_k\to 0 
$$
of comodules. Note that $N^s_k=0$ if $s+k>n$, and $N^s_{n-s}=M^s_{n-s}$.
The definition gives rise to a short exact sequence
 $$
 0\to M^0_n\xar{\ph} M^1_{n-1}\xar{v_{n-1}}M^1_{n-1}\to 0 \lnr{SES}
 $$
 of comodules.  Here $\ph(x)=x/v_{n-1}$.
 Suppose that we have a commutative diagram
 \xyMr{
 H^0M^1_{n-1}\arr^-{\de_0}\ar@{=}[d]&H^1M^0_n\arr^-{\ph_*}\ar@{=}[d] & B^1\arr^-{v_{n-1}}\ard ^-f& B^1\arr^-{\de_1\circ f}\ard ^-f&H^2M^0_n\ar@{=}[d]\\ 
 H^0M^1_{n-1}\arr^-{\de_0}&H^1M^0_n\arr^-{\ph_*} & H^1M^1_{n-1}\arr^-{v_{n-1}}& H^1M^1_{n-1}\arr^-{\de_1}&H^2M^0_n 
 }{CD}
 in which the lower sequence is the exact sequence associated to the short exact sequence \kko{SES}.
 Then, $f$ is an isomorphism if $B^1$ is $\u$-torsion and the upper sequence is exact (\cf \cite[Remark 3.11]{mrw}).

The structures of cohomologies $H^0M^1_{n-1}$ and $H^2S(n)_*$ for $n\ge 4$ are detemined in  \cite[Th.~5.10]{mrw} and \cite[6.3.14~Th.]{r:book} as follows:
 \ALr{
 H^0M^1_{n-1}&=K_*/k_*\o+ \Op_{i\ge 0,\  p\nmid s} k_*\lrk{(1)_{sp^i/a_i}}
\qand \\[-2mm]
 H^2S(n)_*&= 
\Op_{i=0}^{n-1}\F\langle \ze_nh_i, b_i, g_i, k_i\rangle
 \o+ \!\!\!\!\!\!\!\!\!\! \Op_{\scriptsize\mx{1\le  i+1<j<n\\(i,j)\ne (0,n-1)}}\!\!\!\!\!\!\!\!\! \!\!\!   \F\langle  h_ih_j \rangle
}{H0H2}

\noindent
(see also \kko{H0Sn}).
 Here, 
$$
k_*=\F[\u], \ak K_*=\F[\u,\u^{-1}],
$$
and $a_i$ is the integer in \kko{ai}.
Furthermore, the generators $(1)_{sp^i/a_i}$ denotes 
$$
(1)_{sp^i/a_i}=x_i^s/\u^{a_i}
$$
for $x_i(=x_{n,i})$ given in \cite[(5.11)]{mrw} (see also Lemma \ref{xk}), and 
 $h_i\in H^1S(n)_*$ and $b_i,g_i$, and $k_i\in H^2S(n)_*$ are represented by cocycles as follows:
$$
h_i=\hc{\tp i},\quad b_i=\hc{\b1i},\quad g_i=\hc{G_i}, \qand k_i=\hc{K_i},
$$
where $t_1\in \Om^1_{S(n)_*}\F=S(n)_*$ (see \kko{Sn}), and in $\Om_{S(n)_*}^2\F$, 
\ALr{
\b1i&=\sum_{k=1}^{p-1}\frac1p\C pk t_1^{(p-k)p^i}\ox t_1^{kp^i},\quad G_i=\tp i\ox t_2\pt i+\frac12 t_1^{2p^i}\ox \tp{i+1} \qand\\ K_i&=t_2\pt i\ox \tp {i+1}+\frac12 \tp{i}\ox t_1^{2p^{i+1}}
}{GK}

 The connecting homomorphism $\de_0\cln H^0M^1_{n-1}\to H^1M^0_n$ in \kko{CD} acts on the generators by
 $$
 \de_0((1)_{sp^i/a_i} 
)=\cass{sv_n^{s-1}h_{n-1}&i=0\\ sv_n^{(sp-1)p^{i-1}}h_{[i]-1}&i\ge 1}. \leqno{(\nr)\label{im-de}\mbox{(\cite[(5.18)]{mrw})}}
 $$
 Here,  $[i]$ denotes the integer given in \kko{[i]}. 
 This implies the following:
 \lem{cok}{
 The image of $\ph_*$ in \kko{CD} is isomorphic to
 the direct sum of 
 \begin{enumerate}
 \item 
$\F\lrk{(\ze_n)_{t/1}} $ for $t\in\Z$, 
 \item 
$\F\lrk{(h_{n-1})_{tp-1/1}}$ for $t\in\Z$, 
\item $\F\lrk{\kh j 01}$ for $0\le j\le n-2$, and
 \item $\F\lrk{\kh j{sp^k}1}$ for $(j,s,k)\in A\cup \big\{(n-2,e(n-2),0)\big\}$.
 \end{enumerate} 
 }
\renewcommand{\labelenumi}{\arabic{enumi})}

For each generator $(\xi)_{s/1}$ of the image of $\ph_*$, we consider a question: are there an integer $a(\xi,s)$ and an element $(\xi)_{s/a(\xi,s)}\in H^1M^1_{n-1}$ such that $\u^{a(\xi,s)-1}(\xi)_{s/a(\xi,s)}=(\xi)_{s/1}$ and $\de_1((\xi)_{s/a(\xi,s)})\ne 0$ in \kko{CD} ?
If there is no such integer, then we set $a(\xi,s)=\infty$.
In section five we prove the following proposition:

\prop{delt}{For each generators $(\xi)_{s/1}$ in Lemma \ref{cok}, 

\noindent
{\rm 0)}
$a(h_{n-2}, e(n-2))=\infty$, and
$a(\xi,0)=\infty$ for $\xi=\ze_n$ and $h_j$ $(0\le j\le n-2)$.
\AR{c|c|c|c|c|c|}{
\cline{2-6}
&\xi&s&a(\xi, s)&\de_1((\xi)_{s/a(\xi,s)})&\text{condition}\\
\cline{2-6}\\[-3.5mm]
\cline{2-6}
1)\qquad 
&\ze_n&up^k&a_k&u(\ze_nh_{[k]-1})_{(up-1)p^{k-1}}&p\nmid u,\ k\ge 0\\
\cline{2-6}\\[-3.5mm]
\cline{2-6}
2)\qquad&h_{n-1}&tp-1&p-1&(b_{n-1})_{(t-1)p}&t\in\Z\\ 
\cline{2-6}
}
{\rm 3)}\ak $0\le j\le n-2$, $p\nmid s$.
\AR{|c|c|c|c|c|}{
\hline
\xi&s&a(\xi, s)&\de_1((\xi)_{s/a(\xi,s)})&\text{condition}\\
\hline
\hline
h_0&s&2&s(s+1)(g_{n-1})_{s-p-1}& \\ 
\hline
h_0&tp^2-1&p^2\! -\! p&(b_0)_{tp^2-p}& t\in\Z \\
\hline
h_j&s&1&s(h_{n-1}h_j)_{s-1}& 1\le j\le n-3\\
\hline
h_{n-2}&s&2&s(s-1)(k_{n-2})_{s-2}&p\nmid(s-1)\\ 
\hline
}
\AR{|c|c|c|c|c|}{
\hline
h_{n-2}&tp^r+e(r)&p^r&\mx{\hsp{-2.5cm}(t-1)\times \\(h_{r-1}h_{n-2})_{tp^r+e(r-1)}}&\mx{p\nmid (t-1),\\1\le r\le n-3}\\
\hline
h_{n-2}&\mx{tp^\nmm\qquad \\ \ +e(n-2)}&2p^{n-2}& \mx{\hsp{-2.5cm}t(t-1)\times\\ (g_{n-3})_{(tp-1)p^{n-3}+e(n-3)}}&\mx{(r= n-2)\\ p\nmid t(t-1)}\\
\hline
h_{n-2}&\mx{tp^\nm\qquad \\ \ +e(n-1)}&p^\nm+1&\mx{\hsp{-2.5cm}(1-t)\times\\ (g_{n-2})_{tp^{n-1}+pe(n-3)}}& \mx{(r=n-1)\\p\nmid(t-1)}\\
\hline
h_{n-2}&\mx{tp^n\qquad \\ \ +e(n)}&e(n)&2\mi{n+1} (b_{n-3})_{tp^n+p^{n-1}}&(r=n)\\
\hline
h_{n-2}&\mx{tp^r\quad\qquad \\ \ +e(n-2)}&a_r\! +\! 1& t(g_{n-2})_{(tp-1)p^{r-1}+pe(n-3)}&\mx{r\ge n-1,\\ {[}r]= n-1}\\
\hline
h_{n-2}&\mx{tp^r\quad\qquad \\ \ +e(n-2)}&a_r&\mbox{\small $ t\khh{[r]-1}\nmm{(tp-1)p^{r-1}+e(n-2)}$}&\mx{r\ge n,\\ 1\le [r]\le n-3}\\
\hline
h_{n-2}&\mx{tp^r\quad\qquad \\ \ +e(n-2)}&\mx{a_r\qquad\\+p^{n-2}}& 2 t(g_{n-3})_{(tp-1)p^{r-1}+e(n-3)}&\mx{r\ge n,\\ [r]= n-2}\\
\hline
}

\noindent
{\rm 4)}\ak $0\le j\le n-2$, $s=up^k$ with $p\nmid u$ and $k\ge 1$.

\
{\rm (a)}\ak $j\ne [k+1]-1$ 
\AR{|c|c|c|c|c|}{
\hline
\xi&s&a(\xi, s)&\de_1((\xi)_{s/a(\xi,s)})&\text{condition}\\
\hline
\hline
h_j&up^k&a_k& u(h_{[k]-1}h_j)_{(up-1)p^{k-1}}&\mbox{\small $j\!\not\in\!\{ [k]\!-\!2,[k]\!-\!1\}$}\\
\hline
h_{[k]-2}&up^k&e(2)a_{k-1}&2 u(g_{[k]-2})_{(up^2-e(2))p^{k-2}}&j=[k]-2\\
\hline
h_{0}&up&e(2)&- u(k_{n-1})_{up-2p}&j=k-1=0\\ 
\hline
h_{0}&up^k&e(2)a_{k-1}-1& u(h_{n-2}h_0)_{(up^2-e(2))p^{k-2}+1}&\mbox{\small $k\!>\!1, j\!=\![k]\!-\!1\!=\!0$}\\ 
\hline
h_{[k]-1}&up^k&e(2)a_{k-1}&- u(k_{[k]-2})_{(up^2-e(2))p^{k-2}}&j=[k]-1\ne 0\\ 
\hline
}

\
{\rm (b)}\ak $j=[k+1]-1$, $p\nmid (u+1)$ 
\AR{|c|c|c|c|c|}{
\hline
\xi&s&a(\xi, s)&\de_1((\xi)_{s/a(\xi,s)})&\text{condition}\\
\hline
\hline
h_j&up^k&2 a_k&u(u+1)(g_{[k]-1})_{(up-2)p^{k-1}}&j\ne 0\\
\hline
h_0&up^k&2a_k+1-p&u(u+1)(g_{[k]-1})_{(up-2)p^{k-1}}&[k]=n-1\\
\hline
}

\
{\rm (c)}\ak $j=[k+1]-1$, $p^2\mid (u+1)$ 
\AR{|c|c|c|c|c|}{
\hline
\xi&s&a(\xi, s)&\de_1((\xi)_{s/a(\xi,s)})&\text{condition}\\
\hline
\hline
h_j&(tp^2-1)p^k&(p-1)a_{k+1}&-(b_{j})_{(tp-1)p^{k+1}}&\\ 
\hline
}
}

\medskip

 
 \noindent
 {\it Proof of Theorem \ref{mainA}}.
 Let $B^1$ be the $k_*$-module of the theorem. Then, we see that Im $\ph_*\sus B^1$ by Lemma \ref{cok}. 
 Since $B^1$ is $k_*$-module, we have a homomorphism $\u\cln B^1\to B^1$.
 Since each summand of $B^1$ is a submodule of $H^1M^1_{n-1}$, all the inclusions give rise to a homomorphism $f\cln B^1\to H^1M^1_{n-1}$.
 These yield the commutative diagram \kko{CD}.

It is easy to see that all elements in the column of $\de_1((\xi)_{s/a(\xi,s)})$ of  the tables in Proposition \ref{delt}
are different from each other unless $a(\xi,s)=\infty$ or coefficients are trivial. 
Therefore, the nontrivial elements $\de_1((\xi)_{s/a(\xi,s)})$ are linealy independent by \kko{M=Sn} and \kko{H0H2}, and hence we see that the upper sequence in \kko{CD} is exact.
Since $B^1$ is $\u$-torsion, we conclude that $f$ is an isomorphism by \cite[Remark 3.11]{mrw}.
 Here, note that 
 $$
 a(h_j,sp^k)=a(j,s,k)
 $$
 for $a(j,s,k)$ in (\ref{ajsk}.1-4).
  \q

\section{Some elements  relevant to the cocycle $z$}

In this section, we study some relations on the cobar complex $\Om^*E(n)_*$ of $E(n)_*(E(n))$-comodules
modulo invariant ideals
$$
J(k)=(p,v_1,\dots,v_{n-2}, v_{n-1}^k)\sus E(n)_*\mbx{for $k>0$.} \lnr{ideal}
$$
In this paper, $v_i$'s denote the Hazewinkel generators.
The differentials $d\cln \Om^kE(n)_*\to \Om^{k+1}E(n)_*$ for $k=0,1$ are given by
\ALr{
d(v)&=\eR(v)-v\mbx{ (for $v\in \Om^0E(n)_*=E(n)_*$),\ak and}\\ d(t)&=1\ox t-\De(t)+t\ox 1 \mbx{ (for $t\in \Om^1E(n)_*=E(n)_*(E(n))$)}
}d
and satisfy
\ALr{
d(vt)&=d(v)\ox t+vd(t)\qand 
d(t\eR(v))= d(t)\eR(v)-t\ox d(v) 
}{dvt}
for $v\in \Om^0E(n)_*$ and $t\in \Om^1E(n)_*$. 
Put

\vsp{-3mm}

$$
T_k=\cass{t_k\pt\nmm&k\le n-1\\
t_k\pt\nmm +C_{p^{n-2}}(\u t_{k+1-n}\pt{n-1}, v_n t_{k-n}\pt{n})\\
\qquad -  C_{p^{n-2}}(t_{k-n}\eR(v_n)\pt{k-n}, t_{k+1-n}\u\pt{k+1-n})&n\le k\le 2n-2},
$$

\vsp{-1mm}

\noindent
where

\vsp{-6mm}

$$
C_{p^m}(x_1,\dots,x_k)=\frac{(\sum x_i)\pt m -\sum x_i\pt m}p.\lnr{Cpr}
$$
We notice that for $k\le 2n-2$,
\ALr{
T_n&\cg t_n\pt \nmm+\u\pt{n-3}v_n^{(p-1)p^{n-3}}\tp{2n-4} \mod J(2p^{n-3}) \mbx{\it and}\\
T_k&\cg t_k\pt\nmm \mod J(p^{n-3}).
}{Tk}
We see from \cite{r:BP} that\\[-2mm]

\noindent
(\nr)\label{3.5}(\text{\cite[Th.~6, Th.~7]{r:BP}}) {\it
For $0\le k\le 2n-2$,\\[-4mm]
\AL{
t_k\eR(v_n)\pt k&\cg \u T_{k+1}^p+v_nT_k\pt 2-\u \pt{k+1}t_{k+1}\mod I_\nm.
}


\noindent
In particular,\\[-6mm]
\AL{
\eR(v_n)&\cg v_n+ \u \tp \nm-\u \pt{}t_{1}\mod I_\nm, \qand\\
t_k\eR(v_n)\pt k&\cg \u t_{k+1}\pt\nm+v_nt_k\pt n-\u \pt{k+1}t_{k+1} 
}
\rmod $I_\nm$ for $k\le n-2$, and \rmod $J(p^{n-2})$ for $n-1\le k\le 2n-2$.
}

\smallskip

\noindent
We also deduce from \cite{r:BP}:\\[-2mm]

\noindent
(\nr)\label{8}(\text{\cite[Th.~8]{r:BP}}) {\it
For $1\le k\le 2n-2$, we have elements $C_{k,n-1}$ and $C_{k,n}$ such that \\[-5mm]
\AL{
d(t_k)&\cg -\sum_{i=1}^{k-1}t_i\ox t_{k-i}\pt i\ \ +\u C_{k,n-1}+v_nC_{k,n}.
}

\vsp{-2.5mm}

\noindent
In particular,\\[-4mm]
$$
C_{k,m}=0\ \text{ if } k\le m,\quad C_{n,n-1}=\b1{n-2}, \qand C_{n+1,n}=\b1{n-1}.
$$
}

\vsp{-2.5mm}

For  later use,  we introduce elements
\ALr{
y_{s,r}&=\sum_{i=s}^r\mi i\u\tpe{r-i+1}{i-s}v_n\te{r-i}t_i\pt{r-i}=v_n y_{s,r-1}^p+\mi r\u\tpe{}{r-s}t_r\\
w_{s,r}&=\sum_{i=1}^r\mi{i+1}\u\te{i-1}t_{s-1+i}\pt{n-1-s}\eR(v_n\tpe{i-1}{r-i}),\\
w_r&=\sum_{i=1}^r\mi{i+1}\u\te{i-1}T_i\eR(v_n\tpe{i-1}{r-i})
}{wn}
\lem{tpk}{
For $n\le r\le 2n-2$,
$$
\tp r\cg v_n\tme{r-n+1}\LR{-y_{1,r-n+1}\eR(v_n\pt{r-n+1})-\mi{r-n}\u\te{r-n+1}t_{r-n+2}\pt\nm+\u\pt{r-n+2}y_{2,r-n+2} }
$$
modulo $I_\nm$ if $r\le 2n-3$, and modulo $J(p^\nmm+e(n-1))$ if $r=2n-2$.
}
\p
For  $r=n$, this holds by \kko{3.5}, since $y_{s,s}=\mi st_s$. Inductively suppose that this holds for $r$ $(\le 2n-3)$. Then,
\AL{
&v_n\te{r+2-n}\tp{r+1}=v_n\LR{v_n\te{r+1-n}\tp{r}}^p\\
&\underset{\scriptsize\mbox{Ind. hyp.}}\cg v_n\LR{-y_{1,r-n+1}^p\eR(v_n\pt{r-n+2})-\mi{r-n}\u\tpe{}{r-n+1}t_{r-n+2}\pt n+\u\pt{r-n+3}y_{2,r-n+2}^p}\\
&\underset{\kko{3.5}}\cg v_n\LR{-y_{1,r-n+1}^p\eR(v_n\pt{r-n+2})+\u\pt{r-n+3}y_{2,r-n+2}^p}\\
&\hs3 -\mi{r-n} \u\tpe{}{r-n+1}\LR{  t_{r-n+2}\eR(v_n \pt {r-n+2})-\u T_{r-n+3}^p+\u\pt{r-n+3}t_{r-n+3}  },
}
and the case for $r+1$ follows from \kko{wn}. \q

\lem{3.6}{ 
For $w_r$ in \kko{wn} and $r\le 2n-2$, we have
$$
d(v_n\te r)\cg \u\pt ry_{1,r}+\u w_{r}^p \mod I_\nm
$$
}

\p 
First we show inductively
$$
\u^pv_nw_{r}\pt2\cg \u w_{r+1}^p-\mi r \u\tpe{}{r+1}t_{r+1}-d(v_n)\eR(v_n\tpe{}r). \lnr{vw}
$$
For the case $r=1$, since $d(v_n)\eR(v_n^p)\cg \u \tp\nm\eR(v_n^p)-\u^pt_1\eR(v_n^p)$, 
\AL{
\u^pv_n\tp n&\underset{\kko{3.5}}\cg \u^p\LR{t_1\eR(v_n^p)-\u t_2\pt\nm+\u\pt2t_2}\\
&\cg \u \LR{\tp\nm\eR(v_n^p)-\u^p t_2\pt\nm}+\u \tpe{}{2}t_{2}-d(v_n)\eR(v_n^p).
}
Suppose now  the case for $r<2n-2$.
Since $w_{r+1}=w_r\eR(v_n\pt{r-1})+\mi r\u\te rT_{r+1}$,
\AL{
\u^pv_nw_{r+1}\pt2&\cg \u^pv_nw_{r}\pt2\eR(v_n\pt {r+1})+\mi r\u\tpe{} {r+1}v_n T_{r+1}\pt 2 \\
&\hspace{-4mm}\underset{\scriptsize \mx{\text{Ind. hyp.}\\ \kko{3.5}}}\cg \LR{\uwave{\u w_{r+1}^p}-\uline{\mi r \u\tpe{}{r+1}t_{r+1}}-d(v_n)\eR(v_n\tpe{}r)}\eR(v_n\pt {r+1})\\[-2mm]
&\hs2 +\mi r\u\tpe{} {r+1}\LR{\uline{t_{r+1}\eR(v_n\pt{r+1})}-\uwave{\u T_{r+2}^p}+\u\pt{r+2}t_{r+2}}.
}
Thus, the induction for \kko{vw} completes.

It is trivial that
the lemma holds for the case $r=0$.
Inductively suppose the case for $r<2n-2$.
Since $d(v_n\te{r+1})=v_nd(v_n\te r)^p+d(v_n)\eR(v_n\tpe{}r)$,
\AL{
d(v_n\te{r+1})&\hspace{-2mm}\underset{\text{Ind.\! hyp.}}\cg v_n\LR{\u\pt ry_{1,r}+\u w_{r}^p}^p+d(v_n)\eR(v_n\tpe{}r)\\
&\underset{\kko{vw}}\cg \uwave{\u\pt {r+1}v_ny_{1,r}^p}+\uline{d(v_n)\eR(v_n\tpe{}r)}\\
&\hs3 +\LR{\u w_{r+1}^p-\uwave{\mi r \u\tpe{}{r+1}t_{r+1}}-\uline{d(v_n)\eR(v_n\tpe{}r)}}
}
The wavy underlined terms  make $\u\pt{r+1}y_{1,r+1}$ by \kko{wn}.
\q

\smallskip

We notice here that 
$$
d(v_n^{e(n-1)})\cg \u\pt{n-1}z-\u z^p \mod I_{n-1}
\leqno{(\nr)\label{zmo}\mbox{(\cite[Th.~6.2.1.1]{mo})}}
$$
for $z$ representing the generator $\u^{e(n-1)}\ze_{n-1}$ (see \kko{dI}), which together with Lemma \ref{3.6} for $r=n-1$ implies
$$
z\cg -w_{n-1} \mod J(p^{n-2})\quad \cg -v_n\te\nmm\tp\nmm \mod I_n. \lnr{zw1} 
$$

\lem{zw}{
$$
z\cg -w_{1,\nm}-\u\pt\nmm v_n\te{n-3}ct_2\pt{n-3} \mod J(p^\nmm+1).
$$
}
\p
Note that  $w_\nm=w_{1,n-1}$,
since $T_i=t_i\pt\nmm$ for $i\le n-1$ by definition.
By \kko{zw1}, we have a cochain $w$ such that
$$
z= -w_{\nm} +\u \pt\nmm w. 
$$
Therefore, it suffices to show that $w\cg -v_n\te{n-3}ct_2\pt{n-3}$ mod $I_n$.
The congruences on $d(v_n\te\nm)$ in Lemma \ref{3.6} and \kko{zmo} make
$$
\u\pt\nm y_{1,\nm}+\u w_{\nm}^p\cg \u \pt\nm \LR{-w_{\nm} +\u \pt\nmm w}-\u \LR{-w_{\nm} +\u \pt\nmm w}^p 
$$
mod $I_\nm$.
It follows that $y_{1,\nm}\cg -w_{\nm} +\u\pt\nmm w-\u w^p$, and so by \kko{Tk} and \kko{wn},
$$
-v_n\te\nmm\tp\nmm\cg -\tp\nmm\eR(v_n\te\nmm)+\u t_2\pt\nmm\eR(v_n\tpe{}{n-3})-\u w^p\mod J(p).
$$
Therefore,
$$
w^p\cg -v_n\tpe{}{n-3}t_1^{p^{n-1}+p^\nmm}+v_n\tpe{}{n-3}t_2\pt\nmm\cg -v_n\tpe{}{n-3}ct_2\pt\nmm\mod J(p-1).
$$
\q

For positive integers  $s$ and $r$ with $s+r\le n+1$ and $s<n$,  put
\AL{
Y_{s,r}&=\sum_{i=1}^{r-1}\mi i\u\te{i-1}t_{s-1+i}\pt{n-1-s}\ox y_{1,r-i}\pt{i-1}\\
W_{s,r}&=\sum_{i=1}^{s-1} t_{s-i}\pt{n-1-s}\ox w_{i,r}\\
B_{s,r}&=\cass{0&s+r\le n\\ \mi r\u^{e(r-1)+p^{r-2}}\b1{n-4+r}&s+r=n+1}.
} 
See \kko{GK} for $b_{1,i}$, and note that 
 $B_{s,r}=-\u B_{s+1,r-1}^p$.

\lem{dw}{Let $s$ and $r$ be positive integers with $s+r\le n+2$ and $s\le n-1$. Then,

\vsp{-5mm}

\AL{
d(w_{s,r}) 
&\cg \cass{-W_{s,r}+\u\pt{r-1}Y_{s,r}-B_{s,r} \mod I_\nm&r\le n\\ 
-B_{1,n+1}\cg \mi{n+1} \Big(\u^{e(n-1)+p^\nmm}v_n\pt\nm\b1{2n-4}&\\
\qquad +\u\te n v_n\pt\nmm\b1{2n-3}\Big) 
 \mod J(e(n)+1)&r=n+1\ (s=1)}
}
Here, $B_{s,r}$ for $s+r=n+2$ are given by
$$
B_{n+2-r,r}=\cass{\u^2\b1\nmm\eR(v_n^p)-\u\te2 v_n\b1\nm-\u^{p+2}\O C&r=3\\
-\u B_{n+3-r,r-1}^p&r\ge 4},
$$
in which $\O C=C_{n+1,n-1}$ in \kko8.
}

\p
For each $s+r$,
we prove this inductively on $r$ based on the relation
$$
w_{s,r}=t_s\pt{n-1-s}\eR(v_n\te{r-1})-\u w_{s+1,r-1}^p
\lnr{wsrp}
$$
seen easily by definition.
If $s+r\le n$, then we start from the case $r=1$, which follows from \kko 8 and the facts $w_{i,1}=t_i\pt{n-1-i}$, $W_{s,1}=\sum_{i=1}^{s-1}t_{s-i}\pt{n-1-s}\ox t_i\pt{n-1-i}$ and $Y_{s,1}=0=B_{s,1}$.
For the case $s+r=n+u$ for $u=1,2$, we start from  the case $r=u+1$. Noticing that 
$w_{i,2}=t_i\pt{n-1-i}\eR(v_n)-\u t_{i+1}\pt{n-1-i}$ and $y_{1,1}=-t_1$,
 we compute by \kko{3.5} and \kko 8:
\AL{
d(w_{n-1,2})&=d(t_\nm\eR(v_n))-d(\u t_n)\cg d(t_\nm)\eR(v_n)-t_\nm\ox d(v_n)-\u d(t_n)\\[-2mm]
&\cg \uwave{-\sum_{i=1}^\nmm t_{\nm-i}\ox t_i\pt{n-1-i} \eR(v_n)}-t_\nm\ox (\uwave{\u\tp\nm}-\u^pt_1)\\[-2.5mm]
&\hs2 +\uwave{\u \sum_{i=1}^\nm t_{n-i}\ox t_i\pt{n-i} }-\u^2\b1\nmm \\[-2.5mm]
&\cg -\sum_{i=1}^\nmm t_{\nm-i}\ox w_{i,2}-\u^p t_\nm\ox y_{1,1}-\u^2\b1\nmm.
}
Similarly, the case $u=2$ follows from
\AL{
d&(w_{n-1,3})\cg d(t_\nm\eR(v_n^{p+1}))-d(\u t_n\eR(v_n^p))+d(\u^{p+1}t_{n+1})\\[-2mm]
&\cg -\sum_{i=1}^{n-2}t_{n-1-i}\ox t_i\pt{n-i-1}\eR(v_n^{p+1})-t_\nm\ox (\u\pt2y_{1,2}+\u w_2^p)\\
&\hs3 +\u \sum_{i=1}^{n-1}t_{n-i}\ox t_i\pt{n-i}\eR(v_n^p)-\u^2\b1\nmm\eR(v_n^p)+\u t_n\ox (\u^p\tp n-\u\pt2 t_1^p) \\[-2mm]
&\hs3  -\u^{p+1}\sum_{i=1}^n t_{n+1-i}\ox t_i\pt{n+1-i}+\u^{p+1}v_n\b1{n-1}+\u^{p+2}\O C\\[-3mm]
&\cg -\sum_{i=1}^{n-2}t_{n-1-i}\ox w_{i,3}-t_\nm\ox (\uwave{\u\pt2y_{1,2}}+\u (\U{t_1\pt\nm\eR(v_n^p)}1-\U{\u^p t_2\pt\nm}3))\\[-3mm]
&\hs3 +\U{\u t_{n-1}\ox t_1\pt{n-1}\eR(v_n^p)}1-\u^2\b1\nmm\eR(v_n^p)+\u t_n\ox (\U{\u^p\tp n}2-\uwave{\u\pt2 t_1^p}) \\[-3mm]
&\hs3  -\u^{p+1}( \U{t_{n}\ox t_1\pt{n}}2+ \U{t_{n-1}\ox t_2\pt{n-1}}3)+\u^{p+1}v_n\b1{n-1}+\u^{p+2}\O C\\[-1mm]
&\cg -W_{n-1,3}+\u\pt2Y_{n-1,3}-B_{n-1,3}.
}
Thus, the first step of the induction completes for each $s+r$.

Suppose the case for $r-1$ with $r\le n$.
Then,  by \kko{wsrp}, \kko 8, Lemma \ref{3.6} with $w_r=w_{1,r}$, and the inductive hypothesis, 
\AL{
d(w_{s,r})&\cg d(t_{s}\pt{n-1-s})\eR(v_n\te {r-1})-t_{s}\pt{n-1-s}\ox d(v_n\te {r-1})-\u d(w_{s+1,r-1})^p\\
&\cg -\sum_{i=1}^{s-1} t_{s-i}\pt{n-1-s}\ox t_i\pt{n-1-i}\eR(v_n\te {r-1})-t_{s}\pt{n-1-s}\ox\LR{\uwave{\u\pt {r-1}y_{1,r-1}}+\uline{\u w_{1,r-1}^p}}\\
&\hspace{-4mm} +\uline{\sum_{i=1}^{s} t_{s+1-i}\pt{n-1-s}\ox \u w_{i,r-1}^p}-\uwave{\u\pt{r-1}\sum_{i=1}^{r-2}\mi i\u\te{i}t_{s+i}\pt{n-1-s}\ox y_{1,r-1-i}\pt{i}}+\u B_{s+1,r-1}^p\\
&\cg -\uwave{\sum_{i=1}^{s-1} t_{s-i}\pt{n-1-s}\ox t_i\pt{n-1-i}\eR(v_n\te {r-1})}+\u\pt{r-1}Y_{s,r}-B_{s,r}\\
&\hs3 +\uwave{\sum_{i=1}^{s-1} t_{s-i}\pt{n-1-s}\ox \u w_{i+1,r-1}^p}.
}
Since the wavy terms in the final right hand side  make $-W_{s,r}$, the case for $r$ holds if $r\le n$.

For the case $(s,r)=(1,n+1)$, we see $w_n^p\cg w_{1,n}^p$ mod $J(e(n))$, since $T_n^p\cg t_n\pt \nm$ mod $J(p)$ by \kko{Tk}.
Therefore, the above computation is also valid modulo $J(e(n)+1)$ in this case. 
It follows that $d(w_{1,n+1})\cg -B_{1,n+1}\cg -\mi n\u\te\nmm B_{n-1,3}\pt\nmm$ mod $J(e(n)+1)$, and the lemma in this case follows.  
\q

\lem{whw}{
Put
$$
\wh w_{2,n-1}= \sum_{i=1}^\nm\mi{i+1}\u\te{i-1}v_n\mpt{n-2+i}t_{i+1}\pt{2n-3}\eR(v_n\tpe{i-1}{n-1-i}) .
$$
Then,
\AL{
d(\wh w_{2,n-1})&\cg \sum_{i=1}^\nm\mi{i}\u\te{i-1}v_n\mpt{n-2+i}t_{1}\pt{2n-3}\ox t_{i}\pt{2n-2}\eR(v_n\tpe{i-1}{n-1-i})\\
&\hs3 +\u\pt\nmm v_n^{e(n-2)-p^{n-2}(p+1)} t_2\pt{2n-3}\ox t_1\pt{2n-3}\mod J(p^\nmm+1).
}
}

\p
We begin with computing the following modulo $J(p^\nmm+1)$:
\AL{
&\sum_{i=1}^\nm\mi{i+1}\u\te{i-1}v_n\mpt{n-2+i}t_{i+1}\pt{2n-3}\ox \u\pt{i-1}w_{n-1-i}\pt i\\[-2mm]
&\cg 
\sum_{i=1}^\nm\mi{i+1}\u\te{i}v_n\mpt{n-2+i}t_{i+1}\pt{2n-3}\ox \sum_{j=1}^{n-1-i}\mi{j+1}\u\tpe i{j-1}t_j\pt{n-2+i}\eR(v_n\tpe{i+j-1}{n-1-i-j}) \\[-2mm]
&\hsp{-.1in}\underset{\scriptsize\mx{I=i+j\\ \kko{3.5}}}\cg  
\sum_{I=2}^\nm\sum_{i=1}^{I-1}\mi{I}\u\te{I-1}v_n\mpt{n-2+i}t_{i+1}\pt{2n-3}\ox v_n^{-p^{n-2+I}+p^{n-2+i}}t_{I-i}\pt{2n-2+i}\eR(v_n\tpe{I-1}{n-1-I}) \\[-2mm]
&\cg 
\sum_{I=2}^\nm\mi{I}\u\te{I-1}v_n\mpt{n-2+I}\sum_{i=2}^{I}t_{i}\pt{2n-3}\ox t_{I-i+1}\pt{2n-3+i}\eR(v_n\tpe{I-1}{n-1-I}) .
}
Since $d(v_n\tpe{i-1}{n-1-i})\cg -\u\pt\nmm v_n^{p^{i-1}e(n-2-i)+p^{n-3}-p^{n-2}} t_1\pt{2n-3}+\u\pt{i-1}w_{n-1-i}\pt i$ mod $J(p^\nmm+1)$ by Lemma \ref{3.6}, \kko{wn} and 
 \kko{3.5}, 
the lemma follows from computation
 \AL{
d(\wh w_{2,n-1})&\cg \sum_{i=1}^\nm\mi{i+1}\u\te{i-1}v_n\mpt{n-2+i}d(t_{i+1}\pt{2n-3})\eR(v_n\tpe{i-1}{n-1-i})\\
&\hs3-\sum_{i=1}^\nm\mi{i+1}\u\te{i-1}v_n\mpt{n-2+i}t_{i+1}\pt{2n-3}\ox d(v_n\tpe{i-1}{n-1-i})\\
&\cg \sum_{i=2}^\nm\mi{i}\u\te{i-1}v_n\mpt{n-2+i}(\sum_{j=1}^it_{j}\pt{2n-3}\ox t_{i+1-j}\pt{2n-3+j})\eR(v_n\tpe{i-1}{n-1-i})\\
& -v_n\mpt{n-1}t_{1}\pt{2n-3}\ox t_{1}\pt{2n-2}\eR(v_n\te{n-2})+\u\pt\nmm v_n^{e(n-2)-p^{n-1}-p^{n-2}} t_2\pt{2n-3}\ox t_1\pt{2n-3}\\
&\hs3 -\sum_{I=2}^\nm\mi{I}\u\te{I-1}v_n\mpt{n-2+I}\sum_{i=2}^{I}t_{i}\pt{2n-3}\ox t_{I-i+1}\pt{2n-3+i}\eR(v_n\tpe{I-1}{n-1-I}) \\
&\cg \sum_{i=2}^\nm\mi{i}\u\te{i-1}v_n\mpt{n-2+i}t_{1}\pt{2n-3}\ox t_{i}\pt{2n-2}\eR(v_n\tpe{i-1}{n-1-i})\\
&\hspace{-3mm} -v_n\mpt{n-1}t_{1}\pt{2n-3}\ox t_{1}\pt{2n-2}\eR(v_n\te{n-2})+\u\pt\nmm v_n^{e(n-2)-p^{n-1}-p^{n-2}} t_2\pt{2n-3}\ox t_1\pt{2n-3}. \qed
}

\smallskip

\prop{wtzt}{
Put 
$$
\wt z_t= -v_n^{tp^\nmm} \LR{z-t\u\pt\nmm \wh w_{2,n-1}-t\u^{2p^\nmm} v_n^{-p^\nmm (p+1)+e(n-2)}(t_1t_2)\pt{2n-3}}.
$$
Then,
$$
d(\wt z_t)\cg t(t-1)\u^{2p^\nmm}v_n^{tp^\nmm+e(n-3)-p^{n-3}}G_{n-3} \mod J(2p^\nmm+1).
$$
}

\p
Since $t_i\pt{n-2}\cg v_n^{p^{n-2}-p^{n-2+i}}t_i\pt{2n-2}+\u\pt\nmm v_n^{-p^{n-2+i}}t_{i+1}\pt{2n-3}$ mod $J(p^\nmm+1)$ by \kko{3.5},
 we obtain
\AL{
w_{1,n-1}
&\cg \sum_{i=1}^\nm \mi {i+1}\u\te{i-1}v_n^{p^{n-2}-p^{n-2+i}}t_i\pt{2n-2}\eR(v_n\tpe{i-1}{n-1-i})+\u\pt{n-2}v_n^{e(n-2)-p^\nm} t_2\pt{2n-3}
}
mod $J(p^\nmm+1)$. 
We compute $d(v_n^{tp^\nmm})$ by \kko{3.5}, and mod $J(2p^\nmm+1)$, $d(-v_n^{tp^\nmm}z)$ is congruent to
\AL{
&d(v_n^{tp^\nmm})\ox (-z) 
\underset{\ref{zw}}\cg t\u\pt\nmm v_n^{(t-1)p^\nmm}\tp{2n-3}\ox \LR{w_{1,n-1}+\u\pt\nmm v_n\te{n-3}ct_2\pt{n-3}}\\[-2mm]
&\hsp{1in} +\C t2\u^{2p^\nmm}v_n^{(t-2)p^\nmm}t_1^{2p^{2n-3}}\ox w_{1,n-1}\\[-3mm]
& \cg t\sum_{i=1}^\nm \mi {i+1}\u^{p^\nmm+e(i-1)}v_n^{tp^{n-2}-p^{n-2+i}}\tp{2n-3}\ox t_i\pt{2n-2}\eR(v_n\tpe{i-1}{n-1-i})\\[-2mm]
& \hs2 +t\u^{2p^\nmm}v_n^{(t-1-p)p^\nmm+e(n-2)}\Big(t_1^{2p^{2n-3}}\ox \tp{2n-2}+\tp{2n-3}\ox  t_2\pt{2n-3}\\[-2mm]
&\hs4 +\tp{2n-3}\ox ct_2\pt{2n-3}+\frac{t-1}2t_1^{2p^{2n-3}}\ox \tp{2n-2}  \Big)\\[-2mm]
&\!\!\!\! \underset{\ref{whw}}\cg -t\u\pt\nmm \LR{d(v_n^{tp^\nmm}\wh w_{2,n-1})-\uwave{t\u\pt\nmm v_n^{(t-1)p^\nmm}\tp{2n-3}\ox \wh w_{2,n-1}}}\\[-2mm]
&\hs1 +t\u^{2p^\nmm}v_n^{(t-1-p)p^\nmm+e(n-2)}\Big(
\tp{2n-3}\ox t_1^{p^{2n-3}(p+1)}+\frac{t+1}2t_1^{2p^{2n-3}}\ox \tp{2n-2} +t_2\pt{2n-3}\ox \tp{2n-3} \Big) 
}
Note that the wavy underlined term is congruent to $t\u\pt\nmm v_n^{(t-1-p)p^\nmm+e(n-2)}(t_1\ox t_2)\pt{2n-3}$.
Since 
\AL{
-d(&t_1t_2)\cg t_1\ox t_2+t_2\ox t_1+t_1^2\ox t_1^{p}+t_1\ox t_1^{p+1}\\
&\cg tt_1\ox t_2+t_1\ox t_1^{p+1}+\frac{t+1}2t_1^2\ox t_1^p+t_2\ox t_1-(t-1)(t_1\ox t_2+\frac12t_1^2\ox t_1^p),
}
these show
\AL{
d(-v_n^{tp^{n-2}}z)\cg & \, -d(t\u\pt\nmm v_n^{tp^{n-2}}\wh w_{2,n-1})\\
 &-t\u^{2p^{n-2}}v_n^{(t-1-p)p^{n-2}+e(n-2)}\LR{d((t_1t_2)\pt{2n-3})-(t-1)G_{2n-3}}.
} 
Note that $G_{2n-3}\cg v_n^{p^\nmm(p+1)-2p^{n-3}}G_{n-3}$  mod $I_n$ by Lemma \ref{gg} below, and the proposition follows.
\q

\section{Elements $x_i$, $g_i$ and $b_i$}

In this section, we elaborate the elements $x_i(=x_{n,i})$ defined in \cite[(5.11)]{mrw}, and
show some relations on the generators $g_i$ as well as $b_i$.

\lem{xk}{
For each $k\ge 0$ we have an element $x_k\in E(n)_*$ such that $x_k\cg v_n\pt k$ \rmod $I_n$,  
$d(x_0)\cg \u \tp{n-1}-\u^pt_1$ \rmod $I_{n-1}$, and
\AL{
d(x_{k}^s)
&\cg 
 \cass{s\u^pv_n^{sp-1}t_1-s\u^{e(2)}v_n^{sp-p-1}t_2\pt{n-1}  &k=1\\
s\u^{a_{k}}x_{k-1}^{sp-1}t_1  +s\u^{a_{k}+a_{k-1}-p}x_{k-2}^{sp^2-e(2)}w_{2}&k>1, [k]=1\\
 s\u^{a_k}x_{k-1}^{sp-1}\tp{[k]-1} -s\u^{a_{k}+a_{k-1}}x_{k-2}^{sp^2-e(2)}t_2\pt{[k]-2}&[k]\ge 2}
}
\rmod $J(a_k+a_{k-1}+1)$,
where $[k]$'s and $a_k$'s are the integers in \kko{[i]} and \kko{ai}, and  $w_{2}=t_1\pt{n-2}\eR(v_n)-\u t_2\pt{n-2}=w_{1,2}$ in Lemma \ref{3.6} and \kko{wn}.
}

\p
Put $x_k=v_n\pt k$ for $0\le k\le n-1$.
By \kko d and \kko{3.5}, we obtain $d(v_n)\cg \u\tp\nm-\u^pt_1$ mod $I_\nm$, and the case $k=0$ follows.
This implies
$d(x_k)\cg \u\pt k \tp{n-1+k}$ mod $J(p^{k+1})$, and the case for $k$ follows from Lemma \ref{tpk} with $y_{1,1}=-t_1$ and $y_{1,k}\cg -v_n\te{k-1}t_1\pt{k-1}+\u\pt{k-1}v_n\te{k-2}t_2\pt{k-2}$ for $k\ge2$.

For $k\ge n$, put inductively
$$
x_{k}=\cass{ 
x_{k-1}^p-\u^{pa_{k-1}-1}x_{k-1}^{p-1}v_n&[k]=1\\
x_{k-1}^p-\u^{a_k+a_{k-1}-p^2-p}x_{k-2}^{p^2-p-1}v_n^{e(2)}&[k]=2\\
x_{k-1}^p& [k]\ge 3
}
$$
and we obtain the lemma inductively by a routine computation using  Lemma \ref{3.6} with \kko{3.5}.
Moreover, we use the relation $x_{k}^{p-1}=x_{k-1}^{p^2-p}+\u^{pa_{k-1}-1}x_{k-1}^{p^2-p-1}v_n$ for the case $[k]=2$.
\q

Consider the cocycles
\ALr{
G'_k&=ct_2\pt k\ox t_1\pt k+\frac12 \tp{k+1}\ox t_1^{2p^k},& G_k''&=\tp k\ox ct_2\pt k+t_2\pt k\ox \tp k\\ 
K'_k&=\tp{k+1}\ox ct_2\pt k+\frac12t_1^{2p^{k+1}}\ox \tp k
}{G}
in $\Om^2E(n)_*/I_n$. 

\lem{gg}{For the cocycles $G_k$, $G_k'$, $G_k''$, $K_k$ and $K_k'$ in \kko{GK} and \kko G, we have
cochains $\dg_k$, $\dg'_k$ and $\dk_k$ such that
\AL{
d(\dg_k)&\cg G_k-G_k'\mod I_{n-1},\\
d(\dg'_k)&\cg -2G_k-G_k''\mod I_{n-1}, \qand\\
d(\dk_k)&\cg K_k-K_k'\mod I_{n-1},
}
and a relation
$$
G_n\cg v_n^{p^2+p-2}G_0 \mod I_n.
$$
Furthermore, we have a cochain $\dg$ such that
$$
d(\dg)\cg \u^{2}G_{n-1}-\u^{p^2+p}G_0 \mod I_\nm.
$$
}

\p
Put 
\AL{
\dg_k&=\frac12t_1^{p^{k+1}+2p^k}-t_1\pt kt_2\pt k, &\dg'_k&=t_1\pt kt_2\pt k,&\dk_k=\frac12t_1^{2p^{k+1}+p^k}-t_1\pt {k+1}t_2\pt k,
}
and the first three relations follow from a computation based on \kko d and \kko 8.
The relation between $G_n$ and $G_0$ follows from \kko{Tk} and \kko{3.5}.

From here to the end of this proof, every congruence is modulo $I_\nm$. 
Put $\dg=\u v_nt_2\pt{n-1}-\dfrac12\u^{p}t_1^2\eR(v_n^p)+\dfrac12v_n^2\tp n$, and compute
\AL{
d(2\dg)&\cg 2\u d(v_n)\ox t_2\pt{n-1}-2\u v_n\tp{n-1}\ox \tp n+2\u^{p}t_1\ox t_1\eR(v_n^p)\\
&\qquad +\u^{p}t_1^2\ox d(v_n^p)+(2v_nd(v_n)+d(v_n)^2)\ox \tp n, 
}
since $d(v_n^2)= 2v_nd(v_n)+d(v_n)^2$.
Note that  $d(v_n)\cg \u\tp{n-1}-\u^pt_1$  and $t_1\eR(v_n^p)\cg \u t_2\pt{n-1}+v_n\tp{n}-\u\pt2 t_2$ by \kko{3.5}.
Then,
\AL{
d(2\dg)
&\cg 2\u \LR{\uwave{\u\tp{n-1}}-\U{\u^pt_1}1}\ox t_2\pt{n-1}+2\u^{p}t_1\ox \LR{\U{\u t_2\pt{n-1}}1+\uwave{v_n\tp{n}}-\uuline{\u\pt2 t_2}}\\
&\ak -\U{2\u v_n\tp{n-1}\ox \tp n}2+\u^{p}t_1^2\ox \LR{\uwave{\u^p\tp n}-\uuline{\u\pt2t_1^p}}\\
&\qquad +\LR{ \U{2\u v_n\tp{n-1}}2-\uwave{2\u^pv_nt_1+d(v_n)^2}}\ox \tp n.
}
Here, the double-underlined terms make $-2\u^{p^2+p}G_0$, and the wavy underlined terms  make $2\u^{2}\tp{n-1}\ox t_2\pt{n-1}+\LR{\u^{p}t_1+d(v_n)}^2\ox \tp n$, which is congruent to $2\u^{2}G_{n-1}$. 
\q

Consider cochains $\wt C_r$ and $C_k'$ defined by
\AL{
\u\pt{r-1} \wt C_r&\cg C_{p^r}(v_n, \u\tp\nm,-\u^pt_1)\mod I_\nm\\
\u^{a_{k}}C_k'&\cg C_p(x_{k},\u^{a_{k}}x_{k-1}^{p-1}\tp{[k]-1}, \u^{a_k+a_{k-1}}\dx_k)\mod I_\nm 
}
for  $C_{p^r}(\cdot)$ in \kko{Cpr}, and for a cochain $\dx_k$ sitting in $d(x_k)\cg \u^{a_{k}}x_{k-1}^{p-1}\tp{[k]-1}+\u^{a_k+a_{k-1}}\dx_k$ mod $I_\nm$ (see Lemma \ref{xk}).
Then, $p\u\pt{r-1} \wt C_r=d(v_n\pt r)-\u\pt r\tp{n-1+r}+\u\pt{r+1}\tp r$ and $p \u^{a_{k}}C_k'=d(x_k^p)-\u^{pa_{k}}x_{k-1}^{p^2-p}\tp{[k]}-\u^{pa_k+pa_{k-1}}\dx_k^p$ by \kko{Cpr} and $d(\tp r)\cg -pb_{1,r-1}$ mod $(p^2)$,
and so we see immediately the following:

\lem{dC}{For the above cochains $\wt C_r$ and $C_k'$,

\vsp{-4mm}

\AL{
\wt C_r&\cg v_n^{(p-1)p^{r-1}}\tp{n+r-2}\mod I_n, \\
d(\wt C_r)&\cg \u^{p^r-p^{r-1}}\b1{r+n-2}-\u^{p^{r+1}-p^{r-1}}\b1{r-1} \mod I_\nm,\\
C_k'&\cg x_{k-1}^{p^2-1}\tp{[k]-1} \mod J(a_{k-1})\qand\\
d(C_k')&\cg  \u^{(p-1)a_{k}}x_{k-1}^{p^2-p}\b1{[k]-1}\mod J((p-1)a_{k}+1).
}
}
\cor{ddw}{
Put
\AL{
\dw_{1,t}&=v_n^{tp^\nm}w_{1,n}+\frac12v_n^{tp^\nm +e(\nmm)}t_1^{2p^\nmm} +\frac t2\u\pt\nm v_n^{tp^\nm+pe(n-3)}t_1^{2p^\nmm}\eR(v_n)\\
& +\u^{p^\nm+1}v_n^{tp^\nm+pe(n-3)}\dg_\nmm +\mi n\u^{e(n-1)+p^{n-3}}v_n^{tp^\nm}\wt C_{n-2}\qand \\
\dw_2&=w_{2,n-1}-\mi n\u^{e(n-2)+p^{n-4}}\wt C_{n-3}
}
Then,
\EN{
\item $d(\dw_{1,t})\cg (1-t)\u^{p^\nm+1}v_n^{tp^\nm+pe(n-3)}G_{n-2}$ \rmod $J(p^\nm+2)$, and 
\item $ d(\dw_2)\cg t_1\pt{n-3}\ox z+\u\pt\nmm v_n\te{n-3} G''_{n-3}$ \rmod $J(p^\nmm+1)$.
}
}
\p 
By definition, we see
\AL{ w_{1,n}
&\cg v_n\tpe{}{n-2}(\tp\nmm\eR(v_n)-\u t_2\pt\nmm)\qand\\
Y_{1,n}& +d(\frac12 v_n\te\nmm t_1^{2p^{n-2}})\cg \u v_n\tpe{}{n-3}G'_{n-2} \mod J(2).
}
Then, 
\AL{
d&(v_n^{tp^\nm}w_{1,n})
\underset{\ref{dw}}\cg t\u\pt\nm v_n^{tp^\nm-p^\nmm}\tp\nmm\ox v_n\tpe{}{n-2}(\U{\tp\nmm\eR(v_n)}1-\uwave{\u t_2\pt\nmm})\\
& +v_n^{tp^\nm}(\u\pt\nm (\u v_n\tpe{}{n-3} G'_\nmm-d(\frac12 v_n\te\nmm t_1^{2p^\nmm}))
-\mi n\u^{e(n-1)+p^{n-2}}\b1{2n-4})\\
d&(\frac t2\u\pt\nm v_n^{tp^\nm+pe(n-3)}t_1^{2p^\nmm}\eR(v_n))\cg -\U{t\u\pt\nm v_n^{tp^\nm+pe(n-3)}t_1^{p^\nmm}\ox \tp\nmm \eR(v_n)}1 \\
&\hs3-\uwave{\frac t2\u^{p^\nm+1} v_n^{tp^\nm+pe(n-3)}t_1^{2p^\nmm}\ox \tp\nm}
}
mod $J(p^{n-1}+2)$,
in which the wavy underlined terms make $-t\u^{p^\nm+1}v_n^{tp^\nm+pe(n-3)}G_{n-2}$,
and so Lemmas \ref{gg} and \ref{dC} shows the first congruence.


We see $d(w_{2,n-1})\cg -W_{2,n-1}+\u\pt{n-2}Y_{2,n-1}+\mi n\u^{e(n-2)+p^{n-3}}\b1{2n-5}$ by Lemma \ref{dw} and
\AL{
W_{2,n-1}&
\underset{\ref{zw}}\cg -t_1\pt{n-3}\ox (z+\u\pt\nmm v_n\te{n-3}ct_2\pt{n-3}) \mod J(p^{n-2}+1)\\
Y_{2,n-1}&
\cg v_n\te{n-3}t_2\pt{n-3}\ox t_1\pt{n-3} \mod I_n
}
We deduce the second from Lemma  \ref{dC}.
\q

\section{$\de_1$-images}

In this section, 
we prove Proposition \ref{delt}.\\

\noindent
{\it Proof of Proposition  \ref{delt}.}
\smallskip

\noindent
{\bf Part 0):}\ 
Since $z$ is a permanent cycle, we see $a(h_{n-2},e(n-2))=\infty$ by \kko{zw1}. 
Let $Z$ denote a cocycle representing $\ze_n$. By \cite[Th.~6.2.1.1]{mo}, $Z$ is 
homologous to $Z^p$. Since $d(Z)\cg 0$ mod $I_n$, we see that  $d(Z\pt k)\cg 0$ mod $J(p^k)$ for any integer $k>0$, and obtain $a(\ze_n,0)=\infty$. Indeed, $(\ze_n)_{0/p^k}$ is represented by $Z\pt k /\u\pt k$.
$h_j$ is represented by the cocycle $\tp j$. Indeed, $d(\tp j)\cg 0$ mod $(p)$  by \kko 8.
Therefore, $a(h_j,0)=\infty$.
\q


\noindent
{\bf Part 1):}\ 
By the fact on the cocycle $Z$ of Part 0),
this part follows from \kko{im-de} by setting $(\ze_n)_{up^k/a_k}=(1)_{up^k/a_k}\ze_n$. \q

\noindent
{\bf Part 2):}\
This case follows from Lemma \ref{dC} by setting
$$
\kh {n-1}{tp-1}{p-1}=\hc{v_n^{(t-1)p}\wt C_1/\u^{p-1}}.
$$

\vsp{-6mm}
\q

\noindent
{\bf Part 3):}\ 
For the case  $j=0$, consider a cochain
$$
(t_1)_s=v_n^{s-p+1}\tp n+(s+1)\u v_n^{s-p}t_2\pt{n-1},
$$
which is congruent to $v_n^st_1$ modulo $I_n$ by \kko{3.5}.
Then, we obtain
$$
d((t_1)_s)\cg s(s+1)\u^2v_n^{s-p-1}G_{n-1} \mod J(3) \lnr{dt1s}
$$
by computing
\AL{
d(v_n^{s-p+1}\tp n)&\cg \U{(s+1)\u v_n^{s-p}\tp{n-1}\ox \tp n}1+\C{s+1}2\u^2v_n^{s-p-1}t_1^{2p^{n-1}}\ox \tp n\\
d((s+1)\u &v_n^{s-p}t_2\pt{n-1})\\
&\cg -\U{(s+1)\u v_n^{s-p}\tp{n-1}\ox \tp n}1+s(s+1)\u^2 v_n^{s-p-1}\tp{n-1}
\ox t_2\pt{n-1}
}
mod $J(3)$.
Now put $\kh0s2=\left[(t_1)_s/\u^2\right]$, and we see the first one.

If $s=tp^2-1$ under $j=0$, then by Lemma \ref{dC},
$\kh 0{tp^2-1}{p^2-p}=\hc{v_n^{(t-1)p^2}C_1'/\u^{p^2-p}}$ satisfies this case.

For the case $1\le j\le n-3$, the proposition follows from
\AL{
d(v_n^s\tp j)&\cg s\u v_n^{s-1}\tp{n-1}\ox \tp j \mod J(2) 
}
if we put $\kh js1=\hc{v_n^s\tp j/\u}$.

Suppose that $j=n-2$, and put
$$
\kh{n-2}s2=\hc{\LR{v_n^s\tp {n-2}+s\u v_n^{s-1}ct_2\pt{n-2}}/\u^2}.
$$
Then, 
we compute 
\AL{
d(v_n^s\tp {n-2})&\cg s\u v_n^{s-1}\tp{n-1}\ox \tp {n-2}+\C s2\u^2v_n^{s-2}t_1^{2p^{n-1}}\ox \tp{n-2} \\
d(s\u v_n^{s-1}&ct_2\pt{n-2})\cg s(s-1)\u^2 v_n^{s-2}\tp{n-1}\ox ct_2\pt{n-2} -s\u v_n^{s-1}\tp{n-1}\ox \tp{n-2}
}
mod $J(3)$. This gives the case for $j=n-2$ and $p\nmid (s-1)$, 
since $K_i'=\tp{i+1}\ox ct_2\pt i+\dfrac12 t_1^{2p^{i+1}}\ox \tp i$ represents the generator $k_i$ by Lemma \ref{gg}.

We now consider the case where $j=n-2$ and 
$s\cg 1$ $(p)$. 
If $s=tp^r+e(r)$ for $1\le r\le n-3$
, then put
$$
\kh{n-2}{tp^r+e(r)}{p^r}=\hc{-v_n^{tp^r-p^re(n-2-r)}z/\u\pt r}.
$$ 
Note that $v_n^{tp^r-p^re(n-2-r)}=x_r^{t-e(n-2-r)}$.
Since
\AL{
d(v_n^{tp^r-p^re(n-2-r)}z)&\cg (t-1)\u\pt r v_n^{tp^r-p^re(n-2-r)-p^{r-1}}\tp{r-1}\ox z 
}
by Lemma \ref{xk}
and $z
\cg -v_n^{e(n-2)}\tp{n-2}$ mod $I_n$ by \kko{zw1}, we obtain the $\de_1$-image for $r\le n-3$.

If $r=n-2$, 
put
\AL{
&\kh{n-2}{tp^{n-2}+e(n-2)}{2p^\nmm} =\hc{\wt z_t/\u^{2p^\nmm}}.
}
Then, this case follows from Proposition \ref{wtzt}. 

For the case $t\cg 1$ mod $p$, 
put
$$
\kh{n-2}{tp^{n-1}+e(n-1)}{p^{n-1}+1}=\hc{\dw_{1,t}/\u^{p^\nm+1}}.
$$
Then, this case follows 
 from Corollary \ref{ddw} 1).
Furthermore, if this $t\cg 1$ mod $p$, then
$$
\kh\nmm {tp^n+e(n)}{e(n)}=\hc{\LR{v_n^{tp^n}w_{1,n+1}+\mi n\u^{e(n-1)+p^{n-3}}v_n^{tp^n+p^\nm}\wt C_\nmm}/\u^{e(n)}}
$$
is a desired element, which is verified by Lemmas \ref{dw} and \ref{dC} and the relation $\b1{2n-3}\cg v_n^{p^\nm-p^\nmm}\b1{n-3}$ mod $I_n$ obtained by \kko{3.5}.

Turn to the case where the former $t\cg 0$ mod $p$.
Suppose that $r\ge n-1$. Then,
\ALr{
d(x_r^tz)&\!\!\!\underset{\kko{im-de}}\cg t\u^{a_r}x_{r-1}^{tp-1}\tp{[r]-1}\ox z\mod J(a_r+a_{r-1})\\
&\hsp{-.1in}\underset{\scriptsize\mbox{$\mx{\kko{zw1}\\ \kko{wn}}$}} \cg\!\!\! t\u^{a_r}x_{r-1}^{tp-1}\tp{[r]-1}\ox \LR{-\tp\nmm\eR(v_n\te\nmm )+\u t_2\pt\nmm\eR(v_n\tpe{}{n-3})}
}{dz}
mod $J(a_r+p+1)$.
If $[r]=n-1$, then add
\AL{
d(-\frac t2\u^{a_r}x_{r-1}^{tp-1}t_1^{2p^\nmm}\eR(v_n\te\nmm))\cg t&\u^{a_r} x_{r-1}^{tp-1}\tp{n-2}\ox \tp\nmm\eR(v_n\te\nmm)\\
&+\frac t2\u^{a_r}x_{r-1}^{tp-1}t_1^{2p^\nmm}\ox \u v_n\tpe{}{n-3}\tp\nm
}
 to \kko{dz}, and we obtain the proposition in this case by setting 
$$
\kh{n-2}{tp^r+e(n-2)}{a_r+1}=\hc{\LR{x_r^tz-\frac t2\u^{a_r}x_{r-1}^{tp-1}t_1^{2p^\nmm}\eR(v_n\te\nmm)}\big/\u^{a_r+1}}.
$$

The case $1\le [r]\le n-3$ follows from \kko{dz} by $\kh{n-2}{tp^r+e(n-2)}{a_r}=\hc{x_r^tz/\u^{a_r}}$.
Put 
$
\kh{n-2}{tp^r+e(n-2)}{a_r+p^{n-2}}=\hc{\LR{x_r^tz-t\u^{a_r}x_{r-1}^{tp-1}\dw_{2}}\big/\u^{a_r+p^{n-2}}},
$
and
we obtain  the last case $[r]=n-2$ by  the top congruence of \kko{dz}, Corollary \ref{ddw} 2) and
Lemma \ref{gg}.
\q

\noindent
{\bf Part 4)(a):}\ 
Since $d(x_{k}^ut_1\pt j)=d(x_{k}^u)\ox t_1\pt j$, we obtain the cases for $[k]-1\ne j,j+1$ by Lemma \ref{xk}, 
if we put $\kh j{up^k}{a_k}=\hc{x_k^u\tp j/\u^{a_k}}$.

Suppose that $[k]-1\in\{ j,j+1\}$.

If $[k]-1=j+1$, then $[k]\ge 2$, and so $a_k+a_{k-1}=e(2)a_{k-1}$.
In this case, put 
$$
\kh {[k]-2}{up^k}{e(2)a_{k-1}}=\hc{\LR{x_k^u\tp j+u\u^{a_k}x_{k-1}^{up-1}ct_2\pt j}/\u^{e(2)a_{k-1}}}
$$
and we obtain the proposition by Lemmas \ref{xk} and \ref{gg}, since 
\AL{
d(u\u^{a_k}x_{k-1}^{up-1}ct_2\pt j)
&\cg -u\u^{a_k}x_{k-1}^{up-1} \tp{[k]-1}\ox \tp j-u\u^{e(2)a_{k-1}}x_{k-2}^{up^2-e(2)}\tp j\ox ct_2\pt j.
}

For the case $[k]-1=j$, since 
\AL{
d(\frac u2\u^{a_k}x_{k-1}^{up-1}t_1^{2p^j})\cg \cass{
-u\u^{p}v_n^{up-1}t_1\ox t_1-\frac u2\u^{p+1}v_n^{up-2}\tp{n-1}\ox t_1^{2}&k=1\\
-u\u^{a_k}x_{k-1}^{up-1} \tp{j}\ox \tp j-\frac u2\u^{a_k+a_{k-1}}x_{k-2}^{up^2-e(2)}\tp {[j]-1}\ox t_1^{2p^j}&k>1\\
},
}
we see the proposition in this case by Lemma \ref{xk} for
$$
\kh{[k]-1}{up^k}{e(2)a_{k-1}-\wt\de_{k,1}}=
\hc{\LR{x_k^u\tp{[k]-1}+\frac u2\u^{a_k}x_{k-1}^{up-1}t_1^{2p^j}}/\u^{e(2)a_{k-1}-\wt\de_{k,1}}}, 
$$
where $\wt\de_{k,1}$ equals 1 if $k>0$ and $[k]=1$, and 0 otherwise.
We use the relation $t_1\cg v_n^{1-p}\tp n$ mod $I_n$ by \kko{3.5} for the case $k=1$ and $a_k+a_{k-1}-p=e(2)a_{k-1}-1$ for the case $k>1$ and $[k]=1$.
\q

\noindent
{\bf Part 4)(b):}\ 
Note that $k\cg j$ $(n-1)$ for $0\le j\le n-2$ if and only if $[k+1]-1=j$. 
%
Put $(t_1^p)_{sp}=\LR{(t_1)_s}^p$, 
and \kko{dt1s} implies
$$
d((t_1^p)_{sp})\cg s(s+1)\u^{2p}v_n^{sp-p^2-p}G_{n}\underset{\ref{gg}}\cg s(s+1)\u^{2p}v_n^{sp-2}G_0 \mod J(2p+1).
$$
For $k\ge 2$ and $j=[k+1]-1$, we inductively 
define $\bt jk$ by
\AL{
(\tp j)_{sp^{k}}&=(\tp {j-1})^p_{sp^{k-1}} \mbx{for $2\le j\le n-2$,}\\
\u^p (t_1)_{sp^{k}}&=\u (t_1^p)_{sp^{k-n+2}}\pt{n-2}-d(v_n^{sp^{k}+1}),\qand\\
(t_1^p)_{sp^{k}}&=(t_1)_{sp^{k-1}}^p-s(s+1)\u^{2p a_{k-1}+p-p^2-2}v_n^{(sp-2)p^{k-1}}\dg,
} 
and obtain  that
$$
d(\bt j{sp^k})\cg s(s+1) \u^{\wt a_{k}}v_n^{(sp-2)p^{k-1}}G_{[j]-1} \mod J(\wt a_k+p^{[j]-1}-\de_{j,0}),
$$
where $\wt a_{k}=2a_{k}-\de_{j,0}(p-1)$ and $\de_{j,0}$ is the Kronecker delta.
This is verified easily by raising the $p$-th power unless $j= 1$. For the case for $j=1$, we further use  Lemma \ref{gg}. Therefore, we obtain this case by setting
$$
\kh{j}{sp^k}{\wt a_k}=\hc{\bt{j}{sp^k}/\u^{\wt a_k}}.
$$

\vspace{-.2in}
\q

\noindent
{\bf Part 4)(c):}\ 
For the cochain $C'_{k+1}$ in Lemma \ref{dC}, put
$$
\kh j{(tp^2-1)p^k}{(p-1)a_{k+1}}=\hc{x_{k+2}^{t-1}C_{k+1}'/\u^{(p-1)a_{k+1}}},
$$
and we have this case.
\q

\bibliographystyle{amsplain}

\end{document} KOKO IKA WA KUWASHII KEISAN

\hrule
Ravenel's theorem \cite[Th.~6]{r:BP} implies that
$$
\u \pt{k+1}t_{k+1}+t_k\eR(v_n)\pt k\cg \u t_{k+1}\pt\nm+v_nt_k\pt n \mod I_{n-1} \leqno{(Rav)}
$$
for $k\le n-1$. For $n\le k\le 2n-2$,
\cite[Th.~7]{r:BP} implies
\ALeqno{
\u \pt{k+1}&t_{k+1}+t_k\eR(v_n)\pt{k}\\
&\qquad - \u C_{p^{n-1}}(t_{k+1-n}\eR(v_n)\pt{k+1-n}, t_{k+2-n}\u\pt{k+2-n})\\
&\qquad\quad - v_n C_{p^{n}}(t_{k-n}\eR(v_n)\pt{k-n}, t_{k+1-n}\u\pt{k+1-n})\\
&\cg \u t_{k+1}\pt\nm+v_nt_k\pt n \\
&\qquad - \u C_{p^{n-1}}(\u t_{k+2-n}\pt{n-1}, v_nt_{k+1-n}\pt{n})\\
&\qquad\quad - v_n C_{p^{n}}(\u t_{k+1-n}\pt{n-1}, v_n t_{k-n}\pt{n})\\
}{(Rav2)}
Here,
$$
C_{p^m}(x_1,\dots,x_k)=\frac{(\sum x_i)\pt m -\sum x_i\pt m}p.
$$
Put
$$
T_k=\cass{t_k\pt\nmm&k\le n-1\\
t_k\pt\nmm +C_{p^{n-2}}(\u t_{k+1-n}\pt{n-1}, v_n t_{k-n}\pt{n})\\
\qquad -  C_{p^{n-2}}(t_{k-n}\eR(v_n)\pt{k-n}, t_{k+1-n}\u\pt{k+1-n})&n\le k\le 2n-2.}
$$
Then, for $1\le k\le 2n-2$,
\ALeqno{
t_k\eR(v_n)\pt k&\cg \u T_{k+1}^p+v_nT_k\pt 2-\u \pt{k+1}t_{k+1}\mod I_\nm.
}{(Rav3)}

$$
w_{1,r}=\sum_{i=1}^r (-1)^i\vm^{e(i-1)}t_i\pt\nmm \eR(v_n^{p^{i-1}e(r-i)})
$$
For $r\le n$,
\AL{
d(w_{1,r})&\cg \sum_{i=1}^r (-1)^i\vm^{e(i-1)}d(t_i\pt\nmm \eR(v_n^{p^{i-1}e(r-i)}))\\
&\cg \sum_{i=1}^r (-1)^i\vm^{e(i-1)}\LR{d(t_i\pt\nmm) \eR(v_n^{p^{i-1}e(r-i)}) -t_i\pt\nmm \ox d(v_n^{p^{i-1}e(r-i)}) }\\
&\cg -\sum_{i=1}^r (-1)^i\vm^{e(i-1)}\sum_{k=1}^{i-1} t_k\pt\nmm\ox t_{i-k}\pt{k+n-2} \eR(v_n^{p^{i-1}e(r-i)}) \quad(\pm \u^{e(n-1)+p^\nmm}b_{2n-4} \text{ if } r=n)\\
&\qquad- \sum_{i=1}^r (-1)^i\vm^{e(i-1)}t_i\pt\nmm \ox \LR{\u\pt{r-1}y_{1,r-i}\pt{i-1}-\u\pt{i-1}w_{r-i}\pt i    }\\
&\cg -\sum_{i=1}^r\sum_{k=1}^{i-1} (-1)^i\vm^{e(i-1)} t_k\pt\nmm\ox t_{i-k}\pt{k+n-2} \eR(v_n^{p^{i-1}e(r-i)}) \quad(\pm \u^{e(n-1)+p^\nmm}b_{2n-4} \text{ if } r=n)\\
&\qquad- \sum_{i=1}^r (-1)^i\vm^{p^{r-1}+e(i-1)}t_i\pt\nmm \ox \sum_{k=1}^{r-i} (-1)^{k}\vm^{p^{r-k}e(k-1)}v_n^{p^{i-1}e(r-i-k)}t_k\pt {r-1-k}\\
&\qquad+ \sum_{i=1}^r (-1)^i\vm^{e(i)}t_i\pt\nmm \ox\sum_{k=1}^{r-i} (-1)^k\vm^{p^ie(k-1)}t_k\pt{n-2+i}\eR(v_n^{p^{i+k-1}e(r-i-k)})  \\
&\cg -\sum_{i=1}^r\sum_{k=1}^{i-1} (-1)^i\vm^{e(i-1)} t_k\pt\nmm\ox t_{i-k}\pt{k+n-2} \eR(v_n^{p^{i-1}e(r-i)}) \quad(\pm \u^{e(n-1)+p^\nmm}b_{2n-4} \text{ if } r=n)\\
&\qquad- \sum_{i=1}^r\sum_{k=1}^{r-i} (-1)^{i+k}\vm^{p^{r-k}e(k)+e(i-1)}t_i\pt\nmm \ox v_n^{p^{i-1}e(r-i-k)}t_k\pt {r-1-k}\\
&\qquad+ \sum_{i=1}^r\sum_{k=1}^{r-i} (-1)^{i+k}\vm^{e(i+k-1)}t_i\pt\nmm \ox t_k\pt{n-2+i}\eR(v_n^{p^{i+k-1}e(r-i-k)})  \\
&\cg -\U{\sum_{i=1}^r\sum_{k=1}^{i-1} (-1)^i\vm^{e(i-1)} t_k\pt\nmm\ox t_{i-k}\pt{k+n-2} \eR(v_n^{p^{i-1}e(r-i)})}1 \quad(\pm \u^{e(n-1)+p^\nmm}b_{2n-4} \text{ if } r=n)\\
&\qquad- \sum_{k=1}^{r-1}\sum_{i=1}^{r-k} (-1)^{i+k}\vm^{p^{r-k}e(k)+e(i-1)}t_i\pt\nmm \eR( v_n^{p^{i-1}e(r-i-k)})\ox t_k\pt {r-1-k}\\
&\qquad+ \U{\sum_{I=2}^r\sum_{K=1}^{I-1} (-1)^{I}\vm^{e(I-1)}t_K\pt\nmm \ox t_{I-K}\pt{n-2+K}\eR(v_n^{p^{I-1}e(r-I)})}1  \quad (i+k=I, i=K)\\
&\cg - \sum_{k=1}^{r-1}\mi k\u\tpe{r-k} kw_{1,r-k} \ox t_k\pt {r-1-k}\quad(\pm \u^{e(n-1)+p^\nmm}b_{2n-4} \text{ if } r=n)\\
}

\lem{dw2r}{
$
d(w_{2,n-1})\cg \tp{n-3}\ox w_{n-1}+\mi n \u^{e(n-2)+p^{n-3}}b_{2n-5}
$ \rmod $J(p^{n-2})$.
}

\p
This follows from a routine computation:
Mod $J(p^{n-2})$,
\AL{
d(w_{2,n-1})&\cg \sum_{i=1}^\nm\mi{i-1}\u\te{i-1}d(t_{i+1}\pt{n-3}\eR(v_n\tpe{i-1}{n-1-i}))\\
&\cg \sum_{i=1}^\nm\mi{i-1}\u\te{i-1}\LR{d(t_{i+1}\pt{n-3})\eR(v_n\tpe{i-1}{n-1-i})-t_{i+1}\pt{n-3}\ox d(v_n\tpe{i-1}{n-1-i})}\\
&\cg \sum_{i=1}^\nm\mi{i}\u\te{i-1}\LR{\sum_{k=1}^i t_k\pt{n-3}\ox t_{i+1-k}\pt{n-3+k}}\eR(v_n\tpe{i-1}{n-1-i})\pm \u^{e(n-2)+p^{n-3}}b_{2n-5}\\
&\qquad +\sum_{i=1}^\nmm\mi{i}\u\te{i-1}t_{i+1}\pt{n-3}\ox \LR{-\u \pt{i-1} \sum_{k=1}^{n-1-i} \mi k\u\tpe{i}{k-1}t_k\pt{n-2+i}\eR(v_n\tpe{k-1+i}{n-1-i-k})}\\
&\cg \sum_{i=1}^\nm\sum_{k=1}^i\mi{i}\u\te{i-1} t_k\pt{n-3}\ox t_{i+1-k}\pt{n-3+k}\eR(v_n\tpe{i-1}{n-1-i})\pm \u^{e(n-2)+p^{n-3}}b_{2n-5}\\
&\qquad -\sum_{i=1}^\nmm \sum_{k=1}^{n-1-i}\mi{i+k}\u\te{i+k-1}t_{i+1}\pt{n-3}\ox \LR{ t_k\pt{n-2+i}\eR(v_n\tpe{k-1+i}{n-1-i-k})}
}
Here,  put
$$
K=i+1\qand i+k=I \qquad \text{( Then}, k=I+1-K)
$$
\AL{
d(w_{2,n-1})&\cg 
\sum_{i=1}^\nm\sum_{k=1}^i\mi{i}\u\te{i-1} t_k\pt{n-3}\ox t_{i+1-k}\pt{n-3+k}\eR(v_n\tpe{i-1}{n-1-i})\pm \u^{e(n-2)+p^{n-3}}b_{2n-5}\\
&\qquad -\sum_{I=2}^\nm \sum_{K=2}^{I}\mi{I}\u\te{I-1}t_{K}\pt{n-3}\ox \LR{ t_{I+1-K}\pt{n-3+K}\eR(v_n\tpe{I-1}{n-1-I})}\\
&\cg 
\sum_{i=1}^\nm\mi{i}\u\te{i-1} t_1\pt{n-3}\ox t_{i}\pt{n-2}\eR(v_n\tpe{i-1}{n-1-i})\\
&\quad +\sum_{i=1}^\nm\sum_{k=2}^i\mi{i}\u\te{i-1} t_k\pt{n-3}\ox t_{i+1-k}\pt{n-3+k}\eR(v_n\tpe{i-1}{n-1-i})\pm \u^{e(n-2)+p^{n-3}}b_{2n-5}\\
&\qquad -\sum_{I=2}^\nm \sum_{K=2}^{I}\mi{I}\u\te{I-1}t_{K}\pt{n-3}\ox \LR{ t_{I+1-K}\pt{n-3+K}\eR(v_n\tpe{I-1}{n-1-I})}\\
&\cg 
\sum_{i=1}^\nm\mi{i}\u\te{i-1} t_1\pt{n-3}\ox t_{i}\pt{n-2}\eR(v_n\tpe{i-1}{n-1-i})\pm \u^{e(n-2)+p^{n-3}}b_{2n-5}\\
}
\AL{
&\cg 
t_1\pt{n-3}\ox \sum_{i=1}^\nm\mi{i}\u\te{i-1} t_{i}\pt{n-2}\eR(v_n\tpe{i-1}{n-1-i})\pm \u^{e(n-2)+p^{n-3}}b_{2n-5}
\\
&\cg 
t_1\pt{n-3}\ox w_{n-1}\pm \u^{e(n-2)+p^{n-3}}b_{2n-5}\\
&\cg 
t_1\pt{n-3}\ox z\pm \u^{e(n-2)+p^{n-3}}b_{2n-5}
}
\q

\begin{description}
\item 
\end{description}
\hrule

\section{Relations on $z$}

In this section we consider the differential $d(v_n^{tp^{n-2}}z)$, which gives $\de_1((h_{n-2})_{tp^{n-2}+e(n-2)})$.

We introduce elements
\ALr{
w_{s,r}
&=\sum_{i=1}^{r}(-1)^{s-1+i}\vm^{e(i-1)}t_{s-1+i}\pt{n-1-s}\eR(v_n^{p^{i-1}e(r-i)}) \\
&=(-1)^st_s\pt{n-1-s}\eR(v_n^{e(r-1)})+\vm w_{s+1,r-1}^p.
}{wsr1}
We would like to consider the element
\AL{
Z&=\sum_{i=1}^\nmm\u\tpe{n-1-i}{i-1} v_n\mpt{n-2-i}w_{i+1,n-i}
=\sum_{i=1}^{n-2} \u\tpe{i}{n-2-i} v_n\mpt{i-1}w_{n-i,i+1}
}

\lem{dw6}{
For positive integers $s,t$ with $s+r\le n+1$,
\AL{
d(w_{s,r})&\cg   \sum_{i=0}^{s-2}(-1)^{s+i}t_{s-1-i}\pt{n-1-s}\ox w_{i+1,r}  +Y_{s,r}\cg X_{s,r}+Y_{x,r}.
}
\rmod $I_{n-1}$. Here,
\AL{
Y_{s,r}&=\sum_{i=1}^{r}(-1)^{s+i}\vm^{p^{r-1}+e(i-1)}t_{s-1+i}\pt{n-1-s}\ox y_{1,r-i}\pt{i-1}\\
&\hsp{1in} \LR{+\mi n \u^{e(r-1)+p^{n-1-s}}\b1{2n-3-s}\ \text{ if } r+s=n+1}.
}
}
\p
\AL{
d(w_{s,r})&\cg \sum_{i=1}^{r}(-1)^{s-1+i}\vm^{e(i-1)}d\LR{t_{s-1+i}\pt{n-1-s}\eR(v_n^{p^{i-1}e(r-i)})} \\
&\cg \sum_{i=1}^{r}(-1)^{s-1+i}\vm^{e(i-1)}\LR{d(t_{s-1+i}\pt{n-1-s})\eR(v_n^{p^{i-1}e(r-i)})-t_{s-1+i}\pt{n-1-s}\ox d(v_n^{p^{i-1}e(r-i)})} \\
&\cg \sum_{i=1}^{r}(-1)^{s+i}\vm^{e(i-1)}\LR{\sum_{k=1}^{s-2+i}t_{s-1+i-k}\pt{n-1-s}\ox t_k\pt{n-2+i-k}}\eR(v_n^{p^{i-1}e(r-i)}) +B_{s,r}\\
&\qquad + \sum_{i=1}^{r}(-1)^{s+i}\vm^{e(i-1)}t_{s-1+i}\pt{n-1-s}\ox (\u\pt{r-1}y_{1,r-i}\pt{i-1}-\u\pt{i-1}w_{r-i}\pt i) \\
&\cg \sum_{i=1}^{r}\sum_{k=1}^{s-2+i}(-1)^{s+i}\vm^{e(i-1)}t_{s-1+i-k}\pt{n-1-s}\ox t_k\pt{n-2+i-k}\eR(v_n^{p^{i-1}e(r-i)})+Y_{s,r} \\
&\qquad - \sum_{i=1}^{r}(-1)^{s+i}\vm^{e(i-1)}t_{s-1+i}\pt{n-1-s}\ox \u\pt{i-1}\sum_{k=1}^{r-i}\mi k\u\tpe{i}{k-1}t_k\pt{n-2+i}\eR(v_n\tpe{i+k-1}{r-i-k})\\
&\cg \sum_{i=1}^{r}\sum_{k=1}^{s-2+i}(-1)^{s+i}\vm^{e(i-1)}t_{s-1+i-k}\pt{n-1-s}\ox t_k\pt{n-2+i-k}\eR(v_n^{p^{i-1}e(r-i)}) +Y_{s,r}\\
&\qquad - \sum_{i=1}^{r}\sum_{k=1}^{r-i}(-1)^{s+i+k}\vm^{e(i+k-1)}t_{s-1+i}\pt{n-1-s}\ox t_k\pt{n-2+i}\eR(v_n\tpe{i+k-1}{r-i-k})
}
Here, 
\AL{
B_{s,r}&=0 \ \text{ if } r+s\le n\ \text{ and } =\mi n \u^{e(r-1)+p^{n-1-s}}\b1{2n-3-s}\ \text{ if } r+s=n+1,\\
Y_{s,r}&=\sum_{i=1}^{r}(-1)^{s+i}\vm^{p^{r-1}+e(i-1)}t_{s-1+i}\pt{n-1-s}\ox y_{1,r-i}\pt{i-1}+B_{s,r}
}
In the last term, replace $i+k$ by $I$, and we obtain 
$$
- \sum_{I=2}^{r}\sum_{k=1}^{I-1}(-1)^{s+I}\vm^{e(I-1)}\ox t_{s-1+I-k}\pt{n-1-s}t_k\pt{n-2+I-k}\eR(v_n\tpe{I-1}{r-I})
$$
Then,
\AL{
d(w_{s,r})&\cg \sum_{k=1}^{s-1}(-1)^{s+1}t_{s-k}\pt{n-1-s}\ox t_k\pt{n-1-k}\eR(v_n^{e(r-1)}) \\
& + \sum_{i=2}^{r}\sum_{k=i}^{s-2+i}(-1)^{s+i}\vm^{e(i-1)}t_{s-1+i-k}\pt{n-1-s}\ox t_k\pt{n-2+i-k}\eR(v_n^{p^{i-1}e(r-i)}) +Y_{s,r}\\
&\cg  \sum_{i=1}^{r}\sum_{k=i}^{s-2+i}(-1)^{s+i}\vm^{e(i-1)}t_{s-1+i-k}\pt{n-1-s}\ox t_k\pt{n-2+i-k}\eR(v_n^{p^{i-1}e(r-i)}) +Y_{s,r}.\\
&\underset{I=k-i}\cg  \sum_{I=0}^{s-2}\sum_{i=1}^{r}(-1)^{s+i}\vm^{e(i-1)}t_{s-1-I}\pt{n-1-s}\ox t_{I+i}\pt{n-2-I}\eR(v_n^{p^{i-1}e(r-i)}) +Y_{s,r}.\\
&\cg  \sum_{I=0}^{s-2}(-1)^{s+I}t_{s-1-I}\pt{n-1-s}\ox w_{I+1,r} +Y_{s,r}.\\
}\q

\lem{dZ}{
Put
\AL{
Z&=\sum_{i=1}^\nmm\u\tpe{n-1-i}{i-1} v_n\mpt{n-2-i}w_{i+1,n-i}
=\sum_{i=1}^{n-2} \u\tpe{i}{n-2-i} v_n\mpt{i-1}w_{n-i,i+1}
}
Then,
\AL{
d(Z)&\cg 
}
}

\p 
For $1\le i\le n-3$, mod $J(e(n-2)+2)$,
\AL{
d(&\u\tpe{n-1-i}{i-1} v_n\mpt{n-2-i}w_{i+1,n-i})\cg \u\tpe{n-1-i}{i-1} \LR{d(v_n\mpt{n-2-i})\ox w_{i+1,n-i}+v_n\mpt{n-2-i}d(w_{i+1,n-i})}\\
&\cg  -\u\tpe{n-2-i}{i} v_n^{-2p^{n-2-i}}\tp{2n-3-i}\ox w_{i+1,n-i}\\
&\quad +\u\tpe{n-1-i}{i-1}v_n\mpt{n-2-i}\LR{ \sum_{j=0}^{i-1}(-1)^{i+j+1}t_{i-j}\pt{n-2-i}\ox w_{j+1,n-i} +Y_{i+1,n-i}}\\
&\underset{\ref{tpk}}\cg  -\u\tpe{n-2-i}{i} v_n^{-2p^{n-2-i}}\LR{v_n\tme{n-2-i} \LR{-y_{1,n-2-i}\eR(v_n\pt{n-2-i})+\mi{n-i}\u\te{n-2-i}t_{n-1-i}\pt\nm}\ox w_{i+1,n-i}}\\
&\quad +\u\tpe{n-1-i}{i-1}v_n\mpt{n-2-i}\LR{ \sum_{j=0}^{i-1}(-1)^{i+j+1}t_{i-j}\pt{n-2-i}\ox w_{j+1,n-i} }\\
&\cg A_i+B_i+C_i}
where
\AL{
A_i&=\u\tpe{n-2-i}{i} v_n^{-p^{n-2-i}-e(n-1-i)} y_{1,n-2-i}\eR(v_n\pt{n-2-i})\ox w_{i+1,n-i}\\
B_i&=-\mi{n-i}\u\te{n-2} v_n^{-p^{n-2-i}-e(n-1-i)} t_{n-1-i}\pt\nm\ox w_{i+1,n-i}\\
C_i&=\u\tpe{n-1-i}{i-1}v_n\mpt{n-2-i}\LR{ \sum_{j=0}^{i-1}(-1)^{i+j+1}t_{i-j}\pt{n-2-i}\ox w_{j+1,n-i} }
}
If $i= n-2$, then mod $J(e(n-2)+2)$,
\AL{
d(&\u\tpe{}{n-3} v_n\tmi w_{n-1,2})\cg \u\tpe{}{n-3} \LR{d(v_n\tmi)\ox w_{n-1,2}+v_n\tmi d(w_{n-1,2})}\\
&\cg  -\u\te{n-2}(v_n^{-2}\tp{n-1}-\u v_n^{-3}t_1^{2p^\nm})\ox w_{n-1,2}\\
&\quad +\u\tpe{}{n-3}v_n\tmi \LR{ \sum_{j=0}^{n-3}(-1)^{n+j+1}t_{b-2-j}\ox w_{n-1,2} +Y_{n-1,2}}\\
&\cg B_{n-2}+D+C_{\nmm}
}
Here
$$
D=\u^{e(n-2)+1}v_n^{-3}t_1^{2p^\nm}\ox w_{n-1,2}.\cg -\mi n \u^{e(n-2)+1}v_n^{-2}t_1^{2p^\nm}\ox  t_\nm.
$$
We claim that
$$
\sum_{i=1}^{n-2}(A_i+C_i)\cg -v_n\te{n-2}y_{1,n-2}\ox w_{1,n-1}\mod J(e(n-2)+2).
$$
\AL{
\sum_{i=1}^{n-2}(A_i+C_i)&\cg \sum_{i=1}^{n-2}\u\tpe{n-2-i}{i} v_n^{-p^{n-2-i}-e(n-1-i)} y_{1,n-2-i}\eR(v_n\pt{n-2-i})\ox w_{i+1,n-i}\\
&\qquad +\sum_{i=1}^{n-2}\u\tpe{n-1-i}{i-1}v_n\mpt{n-2-i}\LR{ \sum_{j=0}^{i-1}(-1)^{i+j+1}t_{i-j}\pt{n-2-i}\ox w_{j+1,n-i} }\\ 
&\cg \sum_{i=1}^{n-2}\u\tpe{n-2-i}{i} v_n^{-p^{n-2-i}-e(n-1-i)}\times\\
&\quad\times  \sum_{j=1}^{n-2-i}\mi j\u\tpe{n-1-i-j}{j-1}v_n\te{n-2-i-j}t_j\pt{n-2-i-j}\eR(v_n\pt{n-2-i})\ox w_{i+1,n-i}\\
&\qquad +\sum_{i=1}^{n-2}\sum_{j=0}^{i-1}(-1)^{i+j+1}\u\tpe{n-1-i}{i-1}v_n\mpt{n-2-i} t_{i-j}\pt{n-2-i}\ox w_{j+1,n-i} \\ 
&\cg \sum_{i=1}^{n-3}\sum_{j=1}^{n-2-i}\mi j\u\tpe{n-1-i-j}{i+j-1} v_n^{-p^{n-2-i-j}e(j+1)}t_j\pt{n-2-i-j}\ox w_{i+1,n-i}\\
&\qquad +\sum_{i=1}^{n-2}\sum_{j=0}^{i-1}(-1)^{i+j+1}\u\tpe{n-1-i}{i-1}v_n\mpt{n-2-i} t_{i-j}\pt{n-2-i}\ox w_{j+1,n-i} \\ 
}
Replace $i+j$ and $i$ by $I$ and $J$, respectively, and we see that the first term equals 
\AL{
\sum_{I=2}^{n-2}\sum_{J=1}^{I-1}\mi {I-J}\u\tpe{n-1-I}{I-1} v_n^{-p^{n-2-I}e(I-J+1)}t_{I-J}\pt{n-2-I}\ox w_{J+1,n-J}
}
Here, for $i>j$,
\AL{
w_{j+1,n-j}&=\sum_{k=1}^{n-j}\mi{j+k}\u\te{k-1}t_{j+k}\pt{n-2-j}\eR(v_n\tpe{k-1}{n-j-k})\\
&=\sum_{k=1}^{n-i}\mi{j+k}\u\te{k-1}t_{j+k}\pt{n-2-j}\eR(v_n\tpe{k-1}{n-j-k})+\sum_{k=n-i+1}^{n-i}\mi{j+k}\u\te{k-1}t_{j+k}\pt{n-2-j}\eR(v_n\tpe{k-1}{n-j-k})\\
&\cg \sum_{k=1}^{n-i}\mi{j+k}\u\te{k-1}t_{j+k}\pt{n-2-j}\eR(v_n\tpe{k-1}{n-i-k})\eR(v_n\tpe{n-1-i}{i-j})\cg w_{j+1,n-i}\eR(v_n\tpe{n-1-i}{i-j}).
}
mod $J(p^{n-1-i})$
Therefore, the first term is
$$
\sum_{i=2}^{n-2}\sum_{j=1}^{i-1}\mi {i+j}\u\tpe{n-1-i}{i-1} v_n^{-p^{n-2-i}}t_{i-j}\pt{n-2-i}\ox w_{j+1,n-i}.
$$
Since 
\AL{
\sum_{i=2}^{n-2}\sum_{j=1}^{i-1}A_{i,j}-\sum_{i=1}^{n-2}\sum_{j=0}^{i-1}A_{i,j}&= \sum_{i=2}^{n-2}\sum_{j=1}^{i-1}A_{i,j}-\sum_{i=1}^{n-2}\LR{A_{i,0}+\sum_{j=1}^{i-1}A_{i,j}}=-\sum_{i=1}^{n-2}A_{i,0},
}
we obtain
\AL{
\sum_{i=1}^{n-2}(A_i+C_i)&\cg -\sum_{i=1}^{n-2}\mi {i}\u\tpe{n-1-i}{i-1} v_n^{-p^{n-2-i}}t_{i}\pt{n-2-i}\ox w_{1,n-i}.\\
&\cg -\sum_{i=1}^{n-2}\mi {i}\u\tpe{n-1-i}{i-1} v_n^{-p^{n-2-i}e(i)}t_{i}\pt{n-2-i}\ox w_{1,n-1}\\
&\cg -v_n\te{n-2}y_{1,n-2}\ox w_{1,n-1}
}
Indeed, $-p^{n-2-i}e(i)=e(n-2-i)-e(n-2)$ and
\AL{
w_{1,n-1}&= \sum_{k=1}^\nm\mi k\u\te{k-1}t_k\pt\nmm\eR(v_n\tpe{k-1}{n-1-k})\\
&\cg \sum_{k=1}^{n-i}\mi k\u\te{k-1}t_k\pt\nmm\eR(v_n\tpe{k-1}{n-i-k})\eR(v_n\tpe{n-i-1}{i-1})\mod J(e(n-i))\\
&\cg v_n\tpe{n-i-1}{i-1}w_{1,n-i}.\mod J(p^{n-i-1}.)
}

\AL{
d(Z)&\cg \sum_{i=1}^\nmm\u\tpe{n-1-i}{i-1} \LR{d(v_n\mpt{n-2-i})\ox w_{i+1,n-i}+v_n\mpt{n-2-i}d(w_{i+1,n-i})}\\
&\cg \sum_{i=1}^{n-3} \u\tpe{n-2-i}{i} v_n^{-(p+1)p^{n-3-i}}\tp{n-3-i}\ox w_{i+1,n-i}\\
&\quad +\sum_{i=1}^\nmm\u\tpe{n-1-i}{i-1}v_n\mpt{n-2-i}\LR{ \sum_{j=0}^{i-1}(-1)^{i+j+1}t_{i-j}\pt{n-2-i}\ox w_{j+1,n-i} +Y_{i+1,n-i}}\\
&\qquad +\u\tpe{}{n-3} \LR{d(v_n\tmi)\ox w_{n-1,2}+v_n\tmi d(w_{n-1,2})}
}
\q

For small $s$ and $r$, we have
\lem{w1}{
$w_{s,0}=0$,
$w_{s,1}=(-1)^st_s\pt{n-1-s}$,
$w_{0,r}=\eR(v_n^{e(r-1)})+\u w_{1,r-1}^p$, which is congruent to $v_n^{e(r-1)}+\u\pt{r-1}y_{1,r-1}$ modulo $I_{n-1}$ if $r<n$, and
$$
w_{1,r}= w_r\mbx{ if $r<n$}
$$
for $w_r$ in \kko{wn}. 
}
\p
The first two are immediate from the definition.
The third one is seen by definition and Lemma \ref{3.6} with the last statement of this lemma.
Since $T_i=t_i\pt{n-2}$ if $r<n$ by Proposition \ref{3.5}, and so the last one follows.
\q

\lem{dwsr}{
Let $r$ and $s$ be
 positive integers with $s<n$. Then,
$$
d(w_{s,r})\cg -W_{s,r}+X_{s,r} 
\mod J(e(n-1)+p^{n-2}) .
$$

\vspace{-.1in}

Here,

\vspace{-.1in}

$$
W_{s,r}=\sum_{i=1}^{r-1}(-1)^i\u^{p^{r-i}e(i)}w_{s,r-i}\ox t_i\pt{r-1-i} \qand X_{s,r}=\sum_{i=1}^{s-1}(-1)^{i+1}t_i\pt{n-1-s}\ox w_{s-i,r}.
$$
}
\p
We verify this by induction on $s$.
The first step:
$$
d(w_{1,r})\cg -W_{1,r}+X_{1,r}\mod J(e(n-1)+p^{n-2})
$$
follows from
Corollary \ref{3.7},
since $X_{1,r}=0$ and moreover $W_{1,r}\cg W_{r}$ mod $J(e(n-1)+p^{n-2})$ by Lemma \ref{w1}.  

Suppose that the case for $s-1$ holds. Then, we see the case for $s$ by the computation:
\AL{
d(\u w_{s,r}^p)&\! \underset{\kko{wsr}}\cg d(w_{s-1,r+1})+(-1)^sd(t_{s-1}\pt{n-s}\eR(v_n^{e(r)}))\\
&\hsp{-.1in} \underset{\scriptsize\mx{\text{ind.hyp.}\\\ref{3.6}}}\cg -\sum_{i=1}^r(-1)^i\u^{p^{r+1-i}e(i)}w_{s-1,r+1-i}\ox t_i\pt{r-i}+X_{s-1,r+1}\\[-3mm]
&\qquad +(-1)^sd(t_{s-1}\pt{n-s})\eR(v_n^{e(r)})-(-1)^st_{s-1}\pt{n-s}\ox \LR{\u\pt ry_{1,r}-\u w_r^p}
}
\AL{\phantom{d(\u w_{s,r}^p)}
&\! \underset{\kko{wsr}}\cg -\sum_{i=1}^r(-1)^i\u^{p^{r+1-i}e(i)}\LR{\U{(-1)^{s-1}t_{s-1}\pt{n-s}\eR(v_n^{e(r-i)})}1+\u w_{s,r-i}^p}\ox t_i\pt{r-i}\\
&\qquad +\uwave{X_{s-1,r+1}-(-1)^s\LR{\sum_{i=1}^{s-2}t_i\pt{n-s}\ox t_{s-1-i}\pt{n-s+i}}\eR(v_n^{e(r)})}\\
&\quad -(-1)^st_{s-1}\pt{n-s}\ox \LR{\U{\u\pt r\sum_{i=1}^r(-1)^i\u^{p^{r-i+1}e(i-1)}v_n^{e(r-i)}t_i\pt{r-i}}1-\uwave{\u w_r^p}}.
}
The wavy underlined terms make
\AL{
X&_{s-1,r+1}-(-1)^s\LR{\sum_{i=1}^{s-2}t_i\pt{n-s}\ox t_{s-1-i}\pt{n-s+i}}\eR(v_n^{e(r)})+\mi s \u t_{s-1}\pt{n-s}\ox  w_r^p\\
&\cg  \sum_{i=1}^{s-2}(-1)^{i+1}t_i\pt{n-s}\ox w_{s-1-i,r+1}-(-1)^s\LR{\sum_{i=1}^{s-2}t_i\pt{n-s}\ox t_{s-1-i}\pt{n-s+i}}\eR(v_n^{e(r)})+\mi s \u t_{s-1}\pt{n-s}\ox  w_r^p\\
&\cg  \sum_{i=1}^{s-2}(-1)^{i+1}t_i\pt{n-s}\ox \LR{w_{s-1-i,r+1}-(-1)^{s-1-i} t_{s-1-i}\pt{n-s+i}\eR(v_n^{e(r)})}+\mi s \u t_{s-1}\pt{n-s}\ox  w_{1,r}^p\\
&\underset{\kko{wsr}}\cg  \sum_{i=1}^{s-1}(-1)^{i+1}t_i\pt{n-s}\ox \u w_{s-i,r}^p\cg \u X_{s,r}^p.
}

\vspace{-.3in}

\q

\lem{dw6}{ For $1\le i\le n-2$,
$$
d(\u\tpe{n-1-i}{i-1} v_n\mpt{n-2-i}w_{i+1,n-i})\cg A_i+B_i+C_i\ (+D \text{ if } i=n-2).
$$
\rmod $J(e(n-2)+2)$.
Here,
\AL{
A_i&= \u\tpe{n-2-i}{i} v_n^{-p^{n-2-i}-e(n-1-i)}y_{1,n-2-i}\eR(v_n\pt{n-2-i})\ox w_{i+1,n-i}\\
B_i&= -\mi {n-i}\u\te{n-2}v_n^{-p^{n-2-i}-e(n-1-i)}t_{n-1-i}\pt\nm\ox w_{i+1,n-i}\\
C_i&= -\u\tpe{n-1-i}{i-1} v_n\mpt{n-2-i}\sum_{k=1}^i \mi kt_k\pt{n-2-i}\ox w_{i+1-k,n-i}\\
D&= -\mi n\u^{e(n-2)+1}v_n^{-2}t_1^{2p^{n-1}}\ox t_\nm .
}
In particular, $A_{n-2}=0$.
}
\p
In this proof, every congruence is modulo $J(e(n-2)+2)$.
For $1\le i\le n-3$,
\AL{
d(&\u\tpe{n-1-i}{i-1} v_n\mpt{n-2-i}w_{i+1,n-i})\\
&\cg \u\tpe{n-1-i}{i-1} d(v_n\mpt{n-2-i})\ox w_{i+1,n-i}+\u\tpe{n-1-i}{i-1} v_n\mpt{n-2-i}d(w_{i+1,n-i})\\
&\cg -\u\tpe{n-1-i}{i-1} \LR{\u\pt{n-2-i} v_n^{-2p^{n-2-i}}\tp{2n-3-i}}\ox w_{i+1,n-i}\\
&\hs3-\u\tpe{n-1-i}{i-1} v_n\mpt{n-2-i}\sum_{k=1}^i \mi kt_k\pt{n-2-i}\ox w_{i+1-k,n-i}\\
&\cg -\u\tpe{n-2-i}{i} v_n^{-2p^{n-2-i}}\Big(v_n\tme{n-2-i}\Big(-y_{1,n-2-i}\eR(v_n\pt{n-2-i})\\
&\hs8 +\mi {n-i}\u\te{n-2-i}t_{n-1-i}\pt\nm\Big)\Big)\ox w_{i+1,n-i}+C_i
}
\AL{&\cg \u\tpe{n-2-i}{i} v_n^{-p^{n-2-i}-e(n-1-i)}y_{1,n-2-i}\eR(v_n\pt{n-2-i})\ox w_{i+1,n-i}\\
&\hs3-\mi {n-i}\u\te{n-2}v_n^{-p^{n-2-i}-e(n-1-i)}t_{n-1-i}\pt\nm\ox w_{i+1,n-i}+C_i\\
&\cg A_i+B_i+C_i.
}
For $i=n-2$,
\AL{
d(&\u\tpe{}{n-3} v_n\tmi w_{n-1,2})\cg \u\tpe{}{n-3}  d(v_n\tmi )\ox w_{n-1,2}+\u\tpe{}{n-3}  v_n\tmi  d(w_{n-1,2})\\
&\cg \u\tpe{}{n-3}  \LR{-\u v_n^{-2}\tp\nm+\u^2 v_n^{-3}t_1^{2p^\nm}}\ox w_{n-1,2}\\
&\hs3 +\u\tpe{}{n-3}  v_n\tmi  \sum_{k=1}^\nmm\mi{k+1}t_k\ox w_{n-1-k,2}\\
&\cg B_{n-2}+D+C_{n-2}.
}
Indeed, $w_{n-1,2}\cg -\mi n v_nt_{n-1}$ mod $I_n$.
\q

\vsp{-.1in}

\lem{A=C}{
$$
\sum _{i=1}^\nmm A_i\cg -\sum_{i=1}^{n-2}C_i-v_n\tme\nmm  y_{1,n-2}\ox w_{1,n-1}, \mod J(e(n-2)+2).
$$
}
\p
\AL{
\sum_{i=1}^{n-2}A_i&=
\sum_{i=1}^{n-3}\u\tpe{n-2-i}{i} v_n^{-p^{n-2-i}-e(n-1-i)}y_{1,n-2-i}\eR(v_n\pt{n-2-i})\ox w_{i+1,n-i}\\[-1mm]
&\cg \sum_{i=1}^{n-3}\u\tpe{n-2-i}{i} v_n^{-e(n-1-i)}y_{1,n-2-i}\ox w_{i+1,n-i}\\[-1mm]
&\cg \sum_{i=1}^{n-3}\u\tpe{n-2-i}{i} v_n^{-e(n-1-i)}\sum_{k=1}^{n-2-i}\mi k\u\tpe{n-1-i-k}{k-1}v_n\te{n-2-i-k}t_k\pt{n-2-i-k}\ox w_{i+1,n-i}\\[-1mm]
&\cg \sum_{i=1}^{n-3}\sum_{k=1}^{n-2-i}\mi k\u\tpe{n-1-i-k}{i+k-1} v_n\tmpe{n-2-i-k}{k+1}t_k\pt{n-2-i-k}\ox w_{i+1,n-i}\\[-1mm]
&\underset{I=i+k}\cg \sum_{I=2}^{n-2}\sum_{k=1}^{I-1}\mi k\u\tpe{n-1-I}{I-1} v_n\tmpe{n-2-I}{k+1}t_k\pt{n-2-I}\ox w_{I+1-k,n-I+k}.
}
Here, mod $J(p^{n-1-i})$,
\ALr{
w_{s,n-i+k}&\cg \sum_{a=1}^{n-i+k}\mi {s-1+a}\u\te{a-1}t_{s-1+a}\pt{n-1-s}\eR(v_n\tpe{a-1}{n-i+k-a})\\[-1mm]
&\cg \sum_{a=1}^{n-i}\mi {s-1+a}\u\te{a-1}t_{s-1+a}\pt{n-1-s}\eR(v_n\tpe{a-1}{n-i+k-a})\\[-1mm]
&\cg \sum_{a=1}^{n-i}\mi {s-1+a}\u\te{a-1}t_{s-1+a}\pt{n-1-s}\eR(v_n\tpe{a-1}{n-i-a})\eR(v_n\tpe{n-i-1}{k})\\[-1mm]
&\cg v_n\tpe{n-i-1}{k}w_{s,n-i}. 
}{ww}
So the term replaced $I$ by $i$ is
\AL{
\mi k&\u\tpe{n-1-i}{i-1} v_n\tmpe{n-2-i}{k+1}t_k\pt{n-2-i}\ox w_{i+1-k,n-i+k}\\
&\cg \mi k\u\tpe{n-1-i}{i-1} v_n\tmpe{n-2-i}{k+1}t_k\pt{n-2-i}\ox v_n\tpe{n-i-1}{k}w_{i+1-k,n-i}\\
&\cg \mi k\u\tpe{n-1-i}{i-1} v_n\mpt{n-2-i}t_k\pt{n-2-i}\ox w_{i+1-k,n-i}
}
mod $J(p^{n-1-i})$, and

\AL{\sum_{i=1}^{n-2}A_i
&\cg \sum_{i=2}^{n-2}\sum_{k=1}^{i-1}\mi k\u\tpe{n-1-i}{i-1} v_n\mpt{n-2-i}t_k\pt{n-2-i}\ox w_{i+1-k,n-i}\\
&\cg \sum_{i=2}^{n-2}\LR{-C_i-\mi i\u\tpe{n-1-i}{i-1} v_n\mpt{n-2-i}t_i\pt{n-2-i}\ox w_{1,n-i}}\\
&\cg \sum_{i=1}^{n-2}\LR{-C_i-\mi i\u\tpe{n-1-i}{i-1} v_n\mpt{n-2-i}t_i\pt{n-2-i}\ox w_{1,n-i}}\\
&\hs3 +C_1- v_n\mpt{n-3}t_1\pt{n-3}\ox w_{1,n-1}\\
&\cg -\sum_{i=1}^{n-2}C_i-v_n\tme\nmm  y_{1,n-2}\ox w_{1,n-1},
} 
since  $w_{1,n-1}=v_n\tpe{n-i-1}{i-1} w_{s,n-i}$
by \kko{ww}  and $e(n-2-i)-e(n-2)=-p^{n-i-2}e(i)$.

\q

\lem{B}{ {\rm Mod} $J(e(n-2)+2)$,
\AL{
\sum_{i=1}^\nmm B_i+d(U)&\cg -\mi n\u\te\nmm v_n^{-e(n-1)} t_{n-1}\pt\nm\ox w_{1,n-1}
-D -\mi n \u^{e(n-2)+1} v_n^{-1}\b1\nmm
}
Here 
$$
U=\mi n\u\te\nmm v_n\tmi\LR{v_n^{-p^\nm}t_n\pt\nm\eR(v_n)-\u v_n\mpt nt_{n+1}\pt\nm}.
$$
}
\p
Put 
$$
\O B_i=\mi i  v_n^{-p^{i-1}-e(i)}t_i\pt\nm\ox w_{n-i,i+1}
$$
Then, 
$$
B_i\cg \u\te\nmm \O B_{n-1-i}\qand \sum_{i=1}^\nmm \O B_{n-1-i}=\sum_{i=1}^\nmm \O B_i.
$$
Mod $J(2)$,
\AL{
\sum_{i=1}^\nmm \O B_i&=\sum_{i=1}^{n-2} \mi i  v_n^{-p^{i-1}-e(i)}t_i\pt\nm\ox w_{n-i,i+1}\\
&\cg \sum_{i=1}^{n-2} \mi i  v_n^{-p^{i-1}-e(i)}t_i\pt\nm\\
&\hsp{.5in} \ox \LR{\mi{n-i}t_{n-i}\pt{i-1}\eR(v_n\te{i})-\mi{n-i}\u t_{n-i+1}\pt{i-1}\eR(v_n\tpe{}{i-1})}
}
Here, by the relations

\AL{
t_{n-i}\pt{i-1}&\cg \cass{v_n^{-p^{n-1}+p^{i-1}}t_{n-i}\pt{n+i-1}&i\ge2\\ v_n^{-p^{n-1}+1}t_{n-1}\pt{n}+\u v_n\mpt\nm t_n\pt\nm&i=1}\mod J(2)
}
and
$$
t_{n-i+1}\pt{i-1}\cg  v_n^{-p^{n}+p^{i-1}}t_{n-i+1}\pt{n+i-1}\mod I_n,
$$
\AL{\sum_{i=1}^\nmm \O B_i
&\cg \mi n\sum_{i=1}^{n-2}   v_n^{-p^{i-1}-1}t_i\pt\nm \ox v_n^{-p^{n-1}+p^{i-1}}t_{n-i}\pt{n-1+i}\eR(v_n)\\
&\hs5+\mi n\u v_n^{-p^\nm-1}\tp\nm\ox t_n\pt\nm\\
&\hsp{.3in} -\mi n\u \sum_{i=1}^{n-2}   v_n^{-p^{i-1}-1}t_i\pt\nm \ox v_n^{-p^{n}+p^{i-1}} t_{n-i+1}\pt{n+i-1}.
}
Noticing that 
\AL{
& v_n^{-p^{i-1}-1}t_i\pt\nm  \ox v_n^{-p^{n-1}+p^{i-1}}t_{n-i}\pt{n-1+i}\eR(v_n)\\
&\quad  \cg \cass{ v_n^{-p^{n-1}-1}t_i\pt\nm \ox t_{n-i}\pt{n-1+i}\eR(v_n)&i\ge 2\\
 v_n^{-p^{n-1}-1}t_1\pt\nm \ox t_{n-1}\pt{n}\eR(v_n)+\u \O D&i=1
}\mod J(2),
}
in which
$$
\O D=v_n^{-p^{n-1}-1}t_1^{2p^\nm} \ox t_{n-1}\pt{n}\cg v_n^{-2}t_1^{2p^\nm} \ox t_{n-1}\mod I_n
$$
and $\mi n\u^{e(\nmm)+1}\O D\cg -D$ mod $J(e(n-2)+2)$.
\AL{\sum_{i=1}^\nmm \O B_i
&\cg \mi nv_n^{-p^{n-1}-1}\sum_{i=1}^{n-2}   t_i\pt\nm \ox t_{n-i}\pt{n-1+i}\eR(v_n)+\mi n\u \O D\\
&\hsp{.1in} +\mi n\u v_n^{-p^\nm-1}\tp\nm\ox t_n\pt\nm-\mi n \u v_n^{-p^{n}-1}\sum_{i=1}^{n-2}   t_i\pt\nm \ox  t_{n-i+1}\pt{n+i-1}
}
For the first and third terms, we have
\AL{
d(v_n^{-1}t_n\pt\nm\eR(v_n))&\cg d(v_n^{-1})\ox t_n\pt\nm\eR(v_n)+v_n^{-1}d(t_n\pt\nm)\eR(v_n)-v_n\tmi t_n\pt\nm \ox d(v_n) \\
&\cg -\u v_n^{-1}\tp\nm\ox t_n\pt\nm-v_n^{-1}\sum_{i=1}^{n-2}   t_i\pt\nm \ox t_{n-i}\pt{n-1+i}\eR(v_n)\\
&\qquad -v_n^{-1}t_{n-1}\pt\nm\ox \tp{2n-2}\eR(v_n)-\u v_n^{-1}t_n\pt\nm\ox \tp\nm.
}
Therefore,
\AL{\sum_{i=1}^\nmm \O B_i&\cg \mi nv_n^{-p^{n-1}}\Big(-d(v_n\tmi t_n\pt\nm \eR(v_n))-v_n\tmi t_{n-1}\pt\nm\ox \tp{2n-2}\eR(v_n)\\
&\hs1 -\U{\u v_n^{-1} t_n\pt\nm\ox \tp\nm}1\Big)+\mi n\u \O D +\mi n \u v_n^{-p^{n}-1}\Big(d(t_{n+1}\pt\nm)\\
&\hs2+t_\nm\pt\nm\ox t_2\pt{2n-2}+\U{t_n\pt\nm\ox t_1\pt{2n-1}}1-v_n\pt\nm \b1\nm\pt\nm\Big).
}
Furthermore, by
$$
t_i\pt{2n-2}\cg v_n^{p^{n-2+i}-p^\nmm}t_i\pt\nmm\mod J(p^{n-2}),
$$
\AL{
&v_n^{-p^\nm -1}t_{n-1}\pt\nm\ox \tp{2n-2}\eR(v_n)-\u v_n^{-p^n -1}t_\nm\pt\nm\ox t_2\pt{2n-2}\\
&\ \cg v_n^{-p^\nm -1} t_{n-1}\pt\nm\ox v_n^{p^{n-1}-p^\nmm}t_1\pt\nmm\eR(v_n)-\u v_n^{-p^n -1}t_\nm\pt\nm\ox v_n^{p^{n}-p^\nmm}t_2\pt\nmm\\
&\ \cg v_n^{-p^\nmm -1} t_{n-1}\pt\nm\ox \LR{t_1\pt\nmm\eR(v_n)-\u  t_2\pt\nmm}\\
&\ \cg v_n^{-e(\nm) } t_{n-1}\pt\nm\ox w_{1,n-1} \mod J(2).
}
We also use the relation
$$
v_n\pt\nm \b1\nm\pt\nm\cg v_n\pt n \b1\nmm \mod J(p^\nm).
$$

\vsp{-.2in}

\q

\prop{Z6}{ Put
\AL{
Z&=\sum_{i=1}^\nmm\u\tpe{n-1-i}{i-1} v_n\mpt{n-2-i}w_{i+1,n-i}
=\sum_{i=1}^{n-2} \u\tpe{i}{n-2-i} v_n\mpt{i-1}w_{n-i,i+1}
}
Then, \rmod $J(e(n-2)+2)$, 
\AL{
d(Z+U)&\cg v_n\mpt\nmm\tp{2n-3}\ox w_{1,n-1}-\mi n \u^{e(n-2)+1} v_n^{-1}\b1\nmm\mod J(2)
}
for $U$ given in Lemma \ref B.
}
\p 
\AL{
d(Z+U)&\underset{\ref{dw}}\cg \sum_{i=1}^\nmm \LR{A_i+B_i+C_i}+D+d(U)\\
&\underset{\ref{A=C}}\cg \sum_{i=1}^\nmm B_i-v_n\tme\nmm y_{1,n-2}\ox w_{1,n-1}+D+d(U)\\
&\underset{\ref{B}}\cg -v_n\tme\nmm y_{1,n-2}\ox w_{1,n-1}+D\\
&\hs3 -\mi n\u\te\nmm v_n^{-e(n-1)} t_{n-1}\pt\nm\ox w_{1,n-1}
-D +\mi n \u^{e(n-2)+1} v_n^{-1}\b1\nmm\\
&\cg v_n\tme\nm \LR{-y_{1,n-2}\eR(v_n\pt\nmm)-\mi n\u\te\nmm  t_{n-1}\pt\nm}\ox w_{1,n-1}\\
&\hs3 -\mi n \u^{e(n-2)+1} v_n^{-1}\b1\nmm\\
&\cg v_n\mpt\nmm\tp{2n-3}\ox w_{1,n-1}-\mi n \u^{e(n-2)+1} v_n^{-1}\b1\nmm.
}

\vsp{-.2in}

\q

\lem{lem;z}{
$$
z\cg w_{1,\nm}-\u\pt\nmm v_n\te{n-3}ct_2\pt{n-3} \mod J(p^\nmm+1).
$$
}
\p
Since $\u\pt\nm y_{1,\nm}-\u w_{1,\nm}^p\cg \u \pt\nm z-\u z^p$ mod $I_\nm$, we have a cochain $w$ such that
$$
z= w_{1,\nm} +\u \pt\nmm w. 
$$
Put these together, and we have
$$
\u\pt\nm y_{1,\nm}-\u w_{1,\nm}^p\cg \u \pt\nm \LR{w_{1,\nm} +\u \pt\nmm w}-\u \LR{w_{1,\nm} +\u \pt\nmm w}^p \mod I_3.\\
$$
It follows that $y_{1,\nm}\cg w_{1,\nm} +\u\pt\nmm w-\u w^p$, and so,
$$
-v_n\te\nmm\tp\nmm\cg -\tp\nmm\eR(v_n\te\nmm)+\u t_2\pt\nmm\eR(v_n\tpe{}{n-3})-\u w^p\mod J(p+1)
$$
and so
$$
w^p\underset{3.8}\cg -t_1^{p^{n-1}+p^\nmm}\eR(v_n\tpe{}{n-3})+t_2\pt\nmm\eR(v_n\tpe{}{n-3})\mod J(p).
$$
Therefore, the lemma follows.
\q

\end{document}